\documentclass[11pt]{article}
\usepackage{amsmath,amssymb,amsthm}
\usepackage[T1]{fontenc}
\usepackage{lmodern}
\usepackage{microtype}
\usepackage{needspace}
\usepackage[a4paper,hmargin=30mm,vmargin=29mm]{geometry}
\usepackage[hidelinks,hypertexnames=false]{hyperref}
\hypersetup{
  pdftitle={The universality of the normal cone in the sum theorem for maximal monotone operators},
  pdfauthor={M. D. Voisei},
  pdfkeywords={maximal monotonicity, normal cone, Fitzpatrick function, sum theorem, type (FPV)},
  pdflang={en}
}
\newtheorem{theorem}{Theorem}
\newtheorem{corollary}[theorem]{Corollary}
\newtheorem{lemma}[theorem]{Lemma}
\newtheorem{proposition}[theorem]{Proposition}
\theoremstyle{definition}
\newtheorem{definition}[theorem]{Definition}
\newtheorem{remark}[theorem]{Remark}
\newtheorem{example}[theorem]{Example}

\title{The universality of the normal cone in the sum theorem for maximal
monotone operators}
\author{M.~D. Voisei}
\date{}

\begin{document}
\maketitle

\begin{abstract}
We characterize the maximal monotone operators $A$ for which
$A+N_C$ is maximal monotone whenever $C$ is closed and convex and
$D(A)\cap\operatorname{int}C\ne\emptyset$. In a barreled locally
convex space this property is equivalent to maximal monotonicity
of $A+B$ for every maximal monotone $B$ with convex domain closure
and $D(A)\cap\operatorname{int}D(B)\ne\emptyset$. The intrinsic
conditions on $A$ are identifiability and thickness of its domain.

For an identifiable maximal monotone $A$ and a fixed $C$ as above,
$A+N_C$ is identifiable precisely when every boundary point of $C$
in the closure of $D(A)\setminus C$ belongs to the closure of
$D(A)\cap\operatorname{bd}C$. For a given maximal monotone $B$
satisfying the interiority condition and $\overline{D(B)}=C$,
it suffices to test this inclusion at boundary points in $D(B)$
to obtain identifiability of $A+B$. In particular, the test is
vacuous when $D(B)$ is open and convex.

We construct two single-valued maximal monotone operators on $c_0$.
The first is of type \textup{(FPV)} and has dense domain, yet its sum
with the normal cone to a half-space fails to be maximal monotone.
This answers two questions of Borwein and Yao in the negative.
The second has an almost convex domain but fails the local
Fitzpatrick inequality. Thus the local and geometric conditions
are independent.
\end{abstract}

\section{Introduction}
\label{sec:intro}

Rockafellar's sum theorem \cite[Theorem~1]{Rockafellar1970} states
that in a reflexive Banach space the sum of two maximal monotone
operators $A$ and $B$ is maximal monotone provided that
\begin{equation}\label{eq:qualification}
D(A)\cap\operatorname{int}D(B)\ne\emptyset .
\end{equation}
Yang \cite{Yang2026} disproved the extension of this assertion to
arbitrary Banach spaces. His counterexamples include both
full-domain perturbations and normal cones. Bo\c{t} \cite{Bot2026}
subsequently gave a simpler example exhibiting the nonconvexity
of the closure of the first domain. Which first summands $A$ give a maximal monotone sum
for \emph{every} maximal monotone $B$ satisfying
\eqref{eq:qualification}?

Call $A$ \emph{distinguished} if $A+N_C$ is maximal monotone for
every closed convex set $C$ such that
$D(A)\cap\operatorname{int}C\ne\emptyset$. We call such a set
\emph{eligible for $A$}. Theorem~\ref{univers-dist} shows that
in a barreled locally convex space, testing these normal cones
suffices for all partners $B$ with convex domain closure.
Moreover, every resulting sum is itself distinguished. In Banach
spaces the assumption on $\overline{D(B)}$ follows from
\eqref{eq:qualification}. In that setting Verona and Verona
\cite{VeronaVerona2022} proved the equivalence and the stability
of the sum under the name $C_0$-maximality.

Our characterization separates two properties of the first
summand. The analytic one is a local Fitzpatrick inequality on
every open convex set meeting $D(A)$. For a nonempty representable
operator this is equivalent to identifiability. The geometric
property is \emph{thickness}. For a domain with convex closure
it amounts to the inclusion
\[
 \operatorname{bd}C\cap\overline{D(A)\setminus C}
 \subseteq \overline{D(A)\cap\operatorname{bd}C}
\]
for every eligible $C$. Thus an exterior net of domain points
converging to the boundary can be replaced by a net of domain
points on that boundary. The local inequality and monotonicity
already imply convexity of the domain closure.

There are two distinct assertions for a fixed set $C$.
For an identifiable maximal monotone $A$, the displayed inclusion
is necessary and sufficient for $A+N_C$ to be identifiable
(Corollary~\ref{cor:normal-and-full}). For a specified maximal
monotone $B$ with $\overline{D(B)}=C$, the proof of
Theorem~\ref{thm:single-boundary-sum} requires the inclusion only
at points of $D(B)$. A finite value of the restricted Fitzpatrick
function at an exterior point would force the first boundary
crossing to lie in $D(B)$. This observation covers partners
with open convex domain, even when the normal cone to its closure
gives a nonmaximal sum.

The two examples in Section~\ref{sec:examples} show why both
properties enter the characterization. In
Example~\ref{ex:boundary-condition-halfspace} the domain is dense
and misses an entire hyperplane. The operator is nevertheless of
type \textup{(FPV)}, the Banach-space terminology for an identifiable
maximal monotone operator. Cutting the graph by one of the two
half-spaces gives a proper monotone restriction. This answers
\cite[Open Problems~4.8 and~4.9]{BorweinYao2014} in the negative.
In Example~\ref{ex:thick-without-lni}, any two domain points can be
joined in the domain by paths arbitrarily close to their segment,
yet the restricted Fitzpatrick inequality fails on an open strip.
Both examples use the block maps of Yang \cite{Yang2026}.

\paragraph{Background and organization.}
This paper revises the author's earlier manuscript
\cite{VoiseiUnpublished}. The planar version of thickness appeared
as property \textup{(P)} in November~2014 \cite{NeutralElement2014}
and was revisited in November~2015 \cite{NeutralElement2015}.
The abstract of the author's talk at the Eighth Congress of
Romanian Mathematicians, Ia\c{s}i, June~2015, announced the
universality of the normal cone \cite{Voisei2015Congress}.
The earlier manuscript gives the characterization of distinguished
operators in \cite[Theorem~11]{VoiseiUnpublished} and the universality
theorem in \cite[Theorem~36]{VoiseiUnpublished}. The note
\cite[Remark~10, Theorem~11, and reference~5]{Voisei2020Sums}
records the connection between distinguishedness and thickness
and invokes that universality theorem for first summands whose
domains have weakly compact closed convex hulls.

Sections~\ref{sec:local-ni-boundary}--\ref{sec:universality}
give the local proof and the characterization. After the examples,
we discuss classes of distinguished operators, the geometry of
boundary crossings, and weak-star limits of rescaled graph values.
Section~\ref{sec:sum-literature} compares the criteria with earlier
sum theorems and examines the counterexamples of Yang and Bo\c{t}.

\section{Notation and definitions}

Throughout, a locally convex space (LCS) is real and Hausdorff. Let
$(X,\tau)$ be an LCS, let $X^*$ be its continuous dual, and write
$\langle x,x^*\rangle=x^*(x)$ for the duality pairing. We use
$w^*=\sigma(X^*,X)$ on $X^*$. Closures, interiors, and boundaries
in $X$ are taken with respect to $\tau$. A \emph{barrel} is a closed,
convex, balanced, absorbing set. The space is \emph{barreled} if
every barrel is a neighborhood of zero.

For $T:X\rightrightarrows X^*$, write
\[
\begin{aligned}
\operatorname{Graph}T&=\{(x,x^*)\in X\times X^*\mid x^*\in T(x)\},\\
D(T)&=\{x\in X\mid T(x)\ne\emptyset\}.
\end{aligned}
\]
For $V\subset X$, the restriction $T|_V$ has graph
$\operatorname{Graph}T\cap(V\times X^*)$.
Write $R(T)=\bigcup_{x\in X}T(x)$ for the range, and let the
inverse $T^{-1}$ have the transposed graph. The sum is the
pointwise Minkowski sum, $(A+B)(x)=A(x)+B(x)$, with domain
$D(A)\cap D(B)$. The indicator $\iota_S$ of a set $S$ is zero
on $S$ and $+\infty$ off $S$. The support function of $S$ is
$\sigma_S(p)=\sup_{x\in S}\langle x,p\rangle$.
For a proper convex function $f:X\to(-\infty,+\infty]$ set
$\operatorname{dom}f=\{x\mid f(x)<+\infty\}$. We use
\[
 \partial f(x)=\{p\in X^*\mid
 f(u)\ge f(x)+\langle u-x,p\rangle\ \text{for all }u\in X\}
 \quad (x\in\operatorname{dom}f),
\]
and $\partial f(x)=\emptyset$ otherwise. Thus $N_C=\partial\iota_C$
for every nonempty closed convex $C$.
We write $\operatorname{core}S$ for the algebraic interior.
$x\in\operatorname{core}S$ if each direction $u\in X$ admits
$\epsilon>0$ with $x+tu\in S$ whenever $|t|<\epsilon$.
A set $S$ is \emph{nearly solid} if $\operatorname{int}S$ is
nonempty and convex and $S\subseteq\overline{\operatorname{int}S}$.
Set $c(x,x^*)=\langle x,x^*\rangle$ and write
$\operatorname{Pr}_X$ for the first-coordinate projection.

\begin{definition}[Monotonicity and monotone relatedness]
The operator $T$ is \emph{monotone} if
\[
\langle x-u,x^*-u^*\rangle\ge0
\quad\text{for all }(x,x^*),(u,u^*)\in\operatorname{Graph}T.
\]
A point $(x,x^*)$ is \emph{monotonically related to $T$} if the same
inequality holds for every $(u,u^*)\in\operatorname{Graph}T$.
A monotone operator is \emph{maximal monotone} if every point
monotonically related to it belongs to its graph. The class of
maximal monotone operators is denoted by $\mathfrak M(X)$.
\end{definition}

\begin{definition}[Normal cones and distinguished operators]
For a closed convex set $C\subset X$, its normal cone is
\[
N_C(x)=
\begin{cases}
\{n\in X^*\mid \langle u-x,n\rangle\le0\text{ for every }u\in C\},
   &x\in C,\\
\emptyset,& x\notin C.
\end{cases}
\]
An operator $T$ is \emph{distinguished} if $T+N_C\in\mathfrak M(X)$
for every closed convex $C\subset X$ with
$D(T)\cap\operatorname{int}C\ne\emptyset$.
\end{definition}

\begin{definition}[Identification and location]
Let $V\subset X$. The set $V$ \emph{identifies} $T$ if every
$(x,x^*)\in V\times X^*$ monotonically related to $T|_V$ belongs
to $\operatorname{Graph}T$. The set $V$ \emph{locates} $T$ if every
such point satisfies $x\in D(T)$. The operator $T$ is
\emph{identifiable}, respectively \emph{locatable}, if every open
convex $V\subset X$ with $V\cap D(T)\ne\emptyset$ identifies,
respectively locates, $T$. In a Banach space a maximal monotone
operator is of type \textup{(FPV)} precisely when it is identifiable.
\end{definition}

\begin{definition}[Representability and the Fitzpatrick function]
An operator $T$ is \emph{representable} if there is a proper convex
$\tau\times w^*$-lower semicontinuous function
$h:X\times X^*\to(-\infty,+\infty]$ such that $h\ge c$ and
$\operatorname{Graph}T=[h=c]$. We call $h$ a \emph{representative} of $T$. For any operator $T$
its Fitzpatrick function is
\[
\varphi_T(x,x^*)=
\sup_{(u,u^*)\in\operatorname{Graph}T}
\bigl(\langle x-u,u^*\rangle+\langle u,x^*\rangle\bigr),
\]
where $\sup\emptyset=-\infty$. Thus the points monotonically
related to $T$ are exactly those in $[\varphi_T\le c]$.
In particular,
\begin{equation}\label{eq:gap}
 \varphi_T(x,p)-\langle x,p\rangle
 =-\inf_{(u,q)\in\operatorname{Graph}T}\langle x-u,p-q\rangle .
\end{equation}
Every representable operator is monotone, as is seen by evaluating
$h\ge c$ at the midpoint of two graph points.
We use the standard facts that for maximal monotone $T$,
$\varphi_T$ is a representative, and that a representable operator
$T$ with $\varphi_T\ge c$ is maximal monotone
\cite[Theorems~2 and~20]{Voisei2019}.
\end{definition}

For $z=(x,x^*)$ and $w=(u,u^*)$, write
$z\cdot w=\langle x,u^*\rangle+\langle u,x^*\rangle$.
We write $f^\square$ for the conjugate in this natural pairing.
For a nonempty operator $T$, put
$c_T=c+\iota_{\operatorname{Graph}T}$ and let $\psi_T$ be the
$\tau\times w^*$-lower semicontinuous convex hull of $c_T$.
For monotone $T$ this is Fitzpatrick's biconjugate $h_T^{**}$,
or equivalently $L_T^*(x^*,x)$ in his notation
\cite[Propositions~4.1--4.2 and Theorem~4.3]{Fitzpatrick1988}.
In our notation, $\varphi_T=c_T^\square=\psi_T^\square$ and
$\psi_T=\varphi_T^\square$ for nonempty monotone $T$.
The usual characterization says that monotonicity is equivalent
to $\operatorname{Graph}T\subseteq[\varphi_T=c]$, and to
$\psi_T\ge c$ for the closed convex envelope of $c_T$. Also
\[
(D(T)\times X^*)\cup(X\times R(T))\subseteq[\varphi_T\ge c],
\]
since the supremum may be tested at a graph point sharing either
coordinate. For a monotone $T$, the conditions
$\operatorname{Graph}T=[\psi_T=c]$ and $\varphi_T\ge c$ together
characterize maximal monotonicity
\cite[Theorem~2]{Voisei2019}.

\begin{definition}[Thickness, cf.~{\cite[Definition~7]{VoiseiUnpublished}}]
Let $S\subseteq X$ and let $C\subseteq X$ be closed and convex.
Write $[\alpha,\omega]$ for the closed segment between $\alpha$ and
$\omega$. The segment-trace of $\alpha\in X$
on $\operatorname{bd}C$ relative to $S$ is
\[
\operatorname{Tr}_{\operatorname{bd}C}(\alpha;S)
=\bigcup_{\omega\in S\setminus C}
  \bigl([\alpha,\omega]\cap\operatorname{bd}C\bigr).
\]
The segment-trace of $S$ on $\operatorname{bd}C$ is
\[
\operatorname{Tr}_{\operatorname{bd}C}S
=\bigcup_{\alpha\in S\cap\operatorname{int}C}
  \operatorname{Tr}_{\operatorname{bd}C}(\alpha;S).
\]
The set $S$ is \emph{thick on $\operatorname{bd}C$} if
$\operatorname{Tr}_{\operatorname{bd}C}S
 \subseteq\overline{S\cap\operatorname{bd}C}$.
It is \emph{thick} if this holds for every closed convex $C\subset X$.
The trace is empty if $S\cap\operatorname{int}C=\emptyset$ or
$S\subseteq C$. In particular, the empty set is thick.
\end{definition}

In $\mathbb R^2$, this thickness condition appeared as property
\textup{(P)} in the Mathematics Stack Exchange question
\cite{NeutralElement2014}, and was revisited in \cite{NeutralElement2015}.
Those posts allow arbitrary convex sets with nonempty interior.
Taking the closure preserves the interior and boundary of such
a set. Moreover, a
segment endpoint already on the boundary belongs to
$S\cap\operatorname{bd}C$.

A subset $Q$ of $X^*$ is equicontinuous if the seminorm
$x\mapsto\sup_{q\in Q}|\langle x,q\rangle|$ is continuous (we take the seminorm to be zero for $Q=\emptyset$).
An operator $B$ is locally equicontinuous at $x$ if some
neighborhood $W$ of $x$ has $B(W)=\bigcup_{w\in W}B(w)$
equicontinuous. For a symmetric zero-neighborhood $W$ we use the
weak-star compact polar
$W^\circ=\{q\in X^*\mid \sup_{w\in W}|\langle w,q\rangle|\le1\}$.

We also use the normal-cone sum formula
$N_L+N_F=N_{L\cap F}$ for closed convex sets $L,F$ with
$L\cap\operatorname{int}F\ne\emptyset$. For completeness, let $z\in L\cap F$ and $n\in N_{L\cap F}(z)$.
The open convex set
\[
\{(u-v,r)\mid u\in L,\
v\in\operatorname{int}F,\ r<\langle u-z,n\rangle\}
\subset X\times\mathbb R
\]
does not contain $(0,0)$. Separating it from $(0,0)$ yields a nonzero
$(\ell,\alpha)\in X^*\times\mathbb R$ with
$\langle u-v,\ell\rangle+\alpha r\le0$ on this set.
We have $\alpha\ge0$ because $r$ is unbounded below, and
$\alpha>0$ because the differences $u-v$ contain a neighborhood of
$0$ (fix $u\in L\cap\operatorname{int}F$). The set being separated
is open because, for each fixed $u$, $v$ varies over an open set
and $r$ over an open ray. Normalize to $\alpha=1$. Taking
$r\uparrow\langle u-z,n\rangle$ and using density of
$\operatorname{int}F$ in $F$ extends the inequality to all
$u\in L$ and $v\in F$.
Taking $v=z$ and $u=z$, respectively, gives
$n+\ell\in N_L(z)$ and $-\ell\in N_F(z)$. The reverse inclusion is
immediate from the defining inequalities.

The normal cone of a closed convex set $C$ with nonempty interior
is maximal monotone. To see this, for $x\notin C$ pick an interior
point $a$ and let $b\in[a,x]\cap\operatorname{bd}C$. By separation,
there is a nonzero $n\in N_C(b)$. Then
$\langle b-a,n\rangle>0$, because $a$ is interior, and
$\langle x-b,n\rangle>0$, because $a,b,x$ lie on this segment
in that order. Testing against $(b,kn)$ for every $k>0$ rules
out any point with first coordinate $x$ from the monotone polar.
For $x\in C$, testing against $(u,0)$ for all $u\in C$ gives
$x^*\in N_C(x)$.

\section{Local inequalities and boundary approximation}
\label{sec:local-ni-boundary}

An operator $A$ is \emph{locally-NI} if every open convex
$V\subset X$ meeting $D(A)$ satisfies
\begin{equation}\label{eq:locally-ni}\tag{LNI}
  \varphi_{A|_V}(y,p)\ge \langle y,p\rangle
  \qquad ((y,p)\in V\times X^*).
\end{equation}
Equivalently, given $(y,p)$ as above and $\varepsilon>0$, some
$(u,a^*)\in\operatorname{Graph}(A|_V)$ satisfies
\begin{equation}\label{eq:witness}\tag{W}
  \langle y-u,a^*-p\rangle>-\varepsilon .
\end{equation}
For a nonempty operator, monotonicity and identifiability are
equivalent to representability together with either locatability
or local NI \cite[Theorem~23]{Voisei2019}. Any of these conditions
implies maximal monotonicity. Moreover, the domain closure of a
monotone locally-NI operator is convex \cite[Theorem~9]{Voisei2019}.
Thus we will not assume convexity of $\overline{D(A)}$ separately.
On $\mathbb R$, the operator $T$ with graph $\{(0,0)\}$ is
represented by $\iota_{\{(0,0)\}}$ and has a convex domain, but
$\varphi_T(1,1)=0<1$. Example~\ref{ex:thick-without-lni} shows
that even a maximal monotone operator with a thick domain and
convex domain closure can fail local NI.

For a set $S$ and a closed convex set $C$ define the boundary
approximation condition for $C$ by
\begin{equation}\label{eq:boundary-approximation}\tag{B}
  \operatorname{bd}C\cap\overline{S\setminus C}
       \subseteq \overline{S\cap\operatorname{bd}C}.
\end{equation}
It says that a boundary point approached by points of $S$ outside
$C$ can also be approached by points of $S$ on $\operatorname{bd}C$.

\Needspace{5\baselineskip}
\begin{lemma}[One interior anchor suffices]\label{thm:boundary-thickness}
Let $C$ be closed and convex, and let $a\in S\cap\operatorname{int}C$.
If all crossings of $[a,u]$, $u\in S\setminus C$, belong to
$\overline{S\cap\operatorname{bd}C}$, then
\eqref{eq:boundary-approximation} holds. If $\overline S$ is convex,
then \eqref{eq:boundary-approximation} implies thickness on
$\operatorname{bd}C$. In particular, $S$ is thick if and only if
$\overline S$ is convex and \eqref{eq:boundary-approximation} holds
for every closed convex $C$ with $S\cap\operatorname{int}C\ne\emptyset$.
\end{lemma}
\begin{proof}
Let $(u_i)$ be a net in $S\setminus C$ converging to
$b\in\operatorname{bd}C$. The unique crossings of $[a,u_i]$ are
$a+(u_i-a)/p_{C-a}(u_i-a)$, where
$p_{C-a}(h)=\inf\{r>0:h\in r(C-a)\}$ is the continuous gauge.
Indeed, $C-a$ is a closed convex neighborhood of zero, so the
gauge is continuous, $C-a=[p_{C-a}\le1]$ and
$\operatorname{int}(C-a)=[p_{C-a}<1]$. Thus $p_{C-a}(b-a)=1$
and the crossings converge to $b$. This proves the first assertion. Conversely, let $b$ be the crossing of a segment
$[\alpha,u]$ from $\alpha\in S\cap\operatorname{int}C$ to
$u\in S\setminus C$. If $\overline S$ is convex, points of $(b,u]$
lie in $\overline S\setminus C$ and hence in $\overline{S\setminus C}$,
as $X\setminus C$ is open. Thus $b$ is in the left side of
\eqref{eq:boundary-approximation}. Finally, if $S$ is thick, every
intermediate point between distinct points of $S$ lies in $\overline S$.
Indeed, a continuous linear functional separating the endpoints
determines a closed half-space through the intermediate point,
with one endpoint in its interior and the other outside. Passing to limits in convex combinations proves that
$\overline S$ is convex.
\end{proof}

\Needspace{9\baselineskip}
\section{A local proof of the sum theorem}

\begin{proposition}[Equicontinuity on compact tubes]\label{prop:compact-tubes}
Let $X$ be a barreled LCS, let $B$ be monotone, and let
$K\subset\operatorname{core}(\operatorname{conv}D(B))$ be compact.
There is an open convex zero-neighborhood $U$ such that $B(K+U)$
is equicontinuous. In particular, if $D(B)$ is nearly solid
and $a,x\in\operatorname{int}D(B)$, one can choose such a tube
around $[a,x]$ contained in $\operatorname{int}D(B)$.
\end{proposition}
\begin{proof}
At each point of $K\cap\overline{D(B)}$ the local equicontinuity
theorem applies, since
\[
 \operatorname{conv}D(B)\subseteq
 \operatorname{Pr}_X(\operatorname{dom}\varphi_B)
\]
by monotonicity and convexity of the projection
\cite[Theorems~8 and~16]{Voisei2013Boundedness}. Outside $\overline{D(B)}$ one may use
a neighborhood disjoint from $D(B)$. Cover $K$ by finitely many
open equicontinuity neighborhoods, as in
\cite[Proposition~26]{VoiseiUnpublished}. The covering argument works
whenever $B$ is locally equicontinuous at every point of $K$. The union $O$ is open,
and the union of the finitely many equicontinuous families of
dual values is equicontinuous. Since $K$ is compact, $K+U\subset O$
for some open convex zero-neighborhood $U$. To obtain $U$, choose
at each point of $K$ a translate of a symmetric zero-neighborhood whose double
still lies in $O$, take a finite subcover of the smaller translates,
and intersect the corresponding neighborhoods. The segment case
follows by restricting $O$ to $\operatorname{int}D(B)$.
\end{proof}

\Needspace{5\baselineskip}
\begin{lemma}[An equicontinuity estimate]\label{lem:polar-estimates}
Suppose $B$ is monotone, $0\in\operatorname{int}D(B)$, and $B$ is
locally equicontinuous at $0$. Choose a symmetric open convex
zero-neighborhood $W\subset D(B)$ such that $B(W)\subset W^\circ$,
where $W^\circ$ is the polar of $W$. Write
\[
P(u)=\sup_{q\in B(W)}|\langle u,q\rangle|,
\qquad
s_W(q)=\sup_{w\in W}\langle w,q\rangle .
\]
Then $P$ is a continuous seminorm and
\begin{align}
  \varphi_B(u,q)&\ge s_W(q)-P(u)-1, \label{eq:representative-bound}\\
  \langle u,q\rangle&\ge s_W(q)-P(u)-1
    &&((u,q)\in\operatorname{Graph}B).\label{eq:monotone-bound}
\end{align}
If $b=tx$ for $0<t<1$ and $\lambda=(1-t)/t$, there are an open
neighborhood $O$ of $b$ and $M_0<\infty$ such that
\begin{equation}\label{eq:boundary-estimate}
 \langle x-u,q\rangle
 \ge \tfrac{\lambda}{2}s_W(q)-\lambda M_0
 \qquad (u\in O,\ q\in B(u)).
\end{equation}
\end{lemma}
\begin{proof}
One obtains $W$ by shrinking an equicontinuity neighborhood until
the corresponding seminorm is at most one there. For each $w\in W$,
choose $b_w^*\in B(w)$. We have
$|\langle u-w,b_w^*\rangle|\le P(u)+1$. Test the Fitzpatrick function
at $(w,b_w^*)$ and take the supremum in $w$ to obtain
\eqref{eq:representative-bound}. For $(u,q)\in\operatorname{Graph}B$,
monotonicity gives
$\langle u,q\rangle\ge\langle w,q\rangle+\langle u-w,b_w^*\rangle$,
which gives \eqref{eq:monotone-bound}. To prove the last estimate,
shrink $O$ so that $P(u)+1\le M_0$ and
$x-(1+\lambda)u\in(\lambda/2)W$ there. This is possible because
$x=(1+\lambda)b$. Use symmetry of $W$ and
$x-u=\lambda u+(x-(1+\lambda)u)$ in
\eqref{eq:monotone-bound}. Notice that $s_W(q)$ is finite for
$q\in R(B)$ by \eqref{eq:monotone-bound}.
\end{proof}

\Needspace{5\baselineskip}
\begin{lemma}[Exact sum representability]\label{lem:exact-sum}
Let $A$ and $B$ be representable by $h_A$ and $h_B$, respectively.
If $B$ is locally equicontinuous at some point of
$D(A)\cap\operatorname{int}D(B)$, then
\[
 h(u,p)=\inf_{q\in X^*}\{h_A(u,p-q)+h_B(u,q)\}
\]
represents $A+B$. The infimum is attained whenever finite.
\end{lemma}
\begin{proof}
We use that every representative $h_T$ dominates $\varphi_T$
\cite[Theorem~3.7]{Fitzpatrick1988}. Indeed, let $w\in\operatorname{Graph}T$
and $h_T(z)<+\infty$. By convexity and $h_T\ge c$,
\[
 (1-t)c(w)+t h_T(z)\ge c(w+t(z-w)),\qquad 0<t<1.
\]
Divide by $t$ after subtracting $c(w)$, then let $t\downarrow0$.
Taking the supremum of the resulting inequalities
$h_T(z)\ge w\cdot z-c(w)$ gives the assertion.

Fix $a\in D(A)\cap\operatorname{int}D(B)$ at which $B$ is locally
equicontinuous, and choose $a^*\in A(a)$ and $b^*\in B(a)$.
For $T=A,B$, use $t^*=a^*,b^*$, respectively, and set
\[
 \widetilde h_T(u,p)=h_T(a+u,t^*+p)
 -\langle a,t^*+p\rangle-\langle u,t^*\rangle .
\]
This represents $u\mapsto T(a+u)-t^*$. Upon adding the two
formulas at $(u,p-q)$ and $(u,q)$ the terms involving
$\langle a,q\rangle$ cancel. The convolution therefore undergoes
the same translation with dual shift $a^*+b^*$. We may assume
$a=a^*=b^*=0$.
Both representatives are now nonnegative since they dominate
their Fitzpatrick functions and both graphs contain $(0,0)$.

Let $E\subset X\times X^*\times\mathbb R$ consist of the triples $(u,p,r)$ for which some $q$ satisfies
$h_A(u,p-q)+h_B(u,q)\le r$. It is convex. For a convergent net of
such triples, choose witnesses $q_i$. From
$h_B\ge\varphi_B$ and \eqref{eq:representative-bound},
\[
 s_W(q_i)\le r_i+P(u_i)+1 .
\]
The right-hand side is eventually bounded. Take a weak-star
convergent subnet of the witnesses in a fixed multiple of
$W^\circ$ and use lower semicontinuity to obtain a witness at the limit. In particular, if $m=h(u,p)$ is finite, then
$(u,p,m+1/n)\in E$ for each $n\ge1$, and closedness gives
$(u,p,m)\in E$. Thus $E$ is the closed epigraph of $h$, and the
infimum is attained wherever finite. The common graph point makes
$h$ proper.
Since each summand majorizes its coupling, $h\ge c$. At equality, an attaining split must give
equality in both representatives, and so gives precisely a value
of $A+B$. Conversely, every sum of two graph values yields equality.
\end{proof}

\Needspace{5\baselineskip}
\begin{remark}
Theorem~36 of \cite{Voisei2019} gives local representability
around each point for two representable operators on a barreled
LCS under \eqref{eq:qualification}. Lemma~\ref{lem:exact-sum}
gives a single representative on $X\times X^*$ in that setting,
since $B$ is locally equicontinuous at the qualification point by
Proposition~\ref{prop:compact-tubes}. The bound on $s_W(q_i)$
also removes the weak boundedness assumption on $D(A)$ used for
global representability in \cite[Section~5.1]{VoiseiC5}.
\end{remark}

In \cite[Theorem~31]{VoiseiUnpublished}, the hypothesis on $D(A)$
is thickness on the entire boundary of $\overline{D(B)}$.
By Lemma~\ref{thm:boundary-thickness} this is equivalent here to
\eqref{eq:boundary-approximation} for $S=D(A)$ and $C=\overline{D(B)}$.
We now restrict the test to those boundary points where $B$ has a
value. Remark~\ref{rem:barrier} shows that this distinction matters
even for two partners having the same domain closure.

\Needspace{5\baselineskip}
\begin{theorem}[A sum theorem with one boundary test]
\label{thm:single-boundary-sum}
Let $X$ be a barreled LCS, $A$ representable and locally-NI, and
$B\in\mathfrak M(X)$. Assume that $C:=\overline{D(B)}$ is convex,
that $D(A)\cap\operatorname{int}D(B)\ne\emptyset$, and that
\begin{equation}\label{eq:pair-test}\tag{B'}
 D(B)\cap\operatorname{bd}C\cap\overline{D(A)\setminus C}
 \ \subseteq\ \overline{D(A)\cap\operatorname{bd}C}.
\end{equation}
Then $A+B$ is identifiable and maximal monotone. Moreover,
\begin{equation}\label{eq:sum-closure}
\overline{D(A+B)}
=\overline{\operatorname{Pr}_X(\operatorname{dom}\varphi_{A+B})}
=\overline{D(A)}\cap C .
\end{equation}
The same conclusions hold on an arbitrary Hausdorff LCS if $B$
is locally equicontinuous on $\operatorname{int}C$.
\end{theorem}

\begin{proof}
Put $S=A+B$ and $K=\overline{D(A)}$. The local characterization
in Section~\ref{sec:local-ni-boundary} gives
$A\in\mathfrak M(X)$ and convexity of $K$.
In the barreled case, $\operatorname{int}D(B)=\operatorname{int}C$ and
$B$ is locally equicontinuous there by \cite[Theorem~2]{Voisei2016}.
Under the alternative hypothesis, fix $y\in\operatorname{int}C$.
Approximate $y$ by
points of $D(B)$ in an equicontinuity neighborhood of $y$, and choose
dual values at those points. The values have a weak-star convergent
subnet in a compact polar. For later use, the general reason the
limit belongs to $B(y)$ is that if $(u_i,q_i)$ are graph points,
$u_i\to y$, $q_i\to q$ weak-star, and $(q_i)$ is equicontinuous,
then
\[
 \langle u_i-v,q_i-v^*\rangle
 =\langle y-v,q_i-v^*\rangle+\langle u_i-y,q_i-v^*\rangle
 \longrightarrow \langle y-v,q-v^*\rangle
\]
for every $(v,v^*)\in\operatorname{Graph}B$. Monotonicity and
maximality then give $q\in B(y)$. This proves
$\operatorname{int}C\subseteq D(B)$ and hence the equality of
interiors in the second case as well. Lemma~\ref{lem:exact-sum} shows
that $S$ is representable. It remains to prove local NI.

Fix an open convex $V$ meeting $D(S)$. The qualification point
can be chosen in $V$. Indeed, if $w\in V\cap D(S)$ and
$a_0\in D(A)\cap\operatorname{int}C$, the open segment from $a_0$
to $w$ lies in $K\cap\operatorname{int}C$ and enters $V$ near $w$. Since $V\cap\operatorname{int}C$ is open and $D(A)$
is dense in $K$, it contains a point of $D(A)$. Translate this
point to $0$ and subtract the chosen values, so that $0\in V$
and $(0,0)$ lies in both graphs. Put $\Phi=\varphi_{S|_V}$ and
fix $(x,x^*)\in V\times X^*$ with $\Phi(x,x^*)<+\infty$.
Formula~\eqref{eq:gap} shows that the difference between the
Fitzpatrick function and the coupling is invariant under the
corresponding translations of graph and argument. Write
$H=\Phi(x,x^*)$. We use repeatedly the inequality
\begin{equation}\label{eq:sum-bound}
 \langle x-u,a^*\rangle+\langle x-u,q\rangle
 \le H-\langle u,x^*\rangle
\end{equation}
for $u\in V\cap D(S)$, $a^*\in A(u)$ and $q\in B(u)$.

\medskip\noindent
\textit{Step 1. Interior points of the ray.}
Let $y=sx\in\operatorname{int}C$ with $0<s<1$. Choose an open
convex tube $U$ about $[0,y]$ in $V\cap\operatorname{int}C$ on
which $B(U)$ is equicontinuous. The finite covering argument of
Proposition~\ref{prop:compact-tubes} applies also under the
alternative hypothesis. Shrinking the added zero-neighborhood
bounds both $|\langle u,x^*\rangle|$ and
$\sup_{q\in B(U)}|\langle x-u,q\rangle|$ on $U$, since the
corresponding continuous seminorms are bounded on the compact segment.
By \eqref{eq:sum-bound}, $\langle x-u,a^*\rangle$ is bounded above
on $\operatorname{Graph}(A|_U)$. Monotonicity with $(0,0)$ gives
\begin{equation}\label{eq:ray-estimate}
 \langle sx-u,a^*\rangle
 =s\langle x-u,a^*\rangle-(1-s)\langle u,a^*\rangle
 \le s\langle x-u,a^*\rangle .
\end{equation}
If $y\notin K$, strong separation gives $\ell\in X^*$ with
$\inf_{u\in K}\langle y-u,\ell\rangle>0$. For large $M>0$ we
would have $\langle y-u,M\ell-a^*\rangle\ge1$ on the restricted
graph, contrary to \eqref{eq:witness} at $(y,M\ell)$ in $U$.
Thus $y\in K$.

\medskip\noindent
\textit{Step 2. An exterior point would force a value of $B$ at the crossing.}
Suppose $x\notin C$, and let $b=tx\in\operatorname{bd}C$,
$0<t<1$. Step~1 gives $b\in K$ by passage to the limit.
Use Lemma~\ref{lem:polar-estimates} at $0$ with
$\lambda=(1-t)/t$. Choose an open neighborhood $O$ of $b$
inside $V$ on which \eqref{eq:boundary-estimate} holds and
$|\langle u,x^*\rangle|$ is bounded. Combining that estimate
with \eqref{eq:sum-bound} gives a constant $M_1$ such that
\begin{equation}\label{eq:crossing-bound}
 \langle x-u,a^*\rangle+\tfrac{\lambda}{2}s_W(q)\le M_1
 \quad(u\in O\cap D(S),\ a^*\in A(u),\ q\in B(u)).
\end{equation}

We will use the following consequence twice. If $u_i\in O\cap D(S)$
converges to $v$ and some $a_i^*\in A(u_i)$ satisfy
$\inf_i\langle x-u_i,a_i^*\rangle>-\infty$, then $v\in D(B)$.
Indeed, arbitrary $q_i\in B(u_i)$ lie in a fixed multiple of
$W^\circ$ by \eqref{eq:crossing-bound}. A weak-star convergent
subnet has its limit in $B(v)$ by the graph argument above.

For each open neighborhood $G$ of $b$ choose $s\in(t/2,t)$ so
close to $t$ that $sx\in G\cap O$. By Step~1, $sx\in K$.
An open convex neighborhood of $sx$ contained in
$G\cap O\cap\operatorname{int}C$ therefore meets $D(A)$.
Apply \eqref{eq:witness} there at $(sx,0)$ with $\varepsilon=1$.
It yields $u\in D(S)\cap G\cap O$ and $a^*\in A(u)$ with
\[
 -1<\langle sx-u,a^*\rangle\le s\langle x-u,a^*\rangle .
\]
In particular $\langle x-u,a^*\rangle>-2/t$. Directing $G$ by
reverse inclusion gives the required net converging to $b$.
We conclude that
\begin{equation}\label{eq:crossing-in-B}
 b\in D(B)\cap\operatorname{bd}C .
\end{equation}

\medskip\noindent
\textit{Step 3. Exclusion of exterior points.}
We claim that $O\cap D(A)\cap\operatorname{bd}C=\emptyset$.
Suppose that $v$ belongs to this intersection and fix $a_v^*\in A(v)$
and $0<r<t$. For $0<\theta<1$ put $y_\theta=(1-\theta)v+\theta rx$.
Step~1 and convexity of $K$ give
$y_\theta\in K\cap\operatorname{int}C$. In any prescribed open
neighborhood of $v$ contained in $O$, take $\theta$ sufficiently
small that $y_\theta$ belongs to it. Choose a smaller open convex
neighborhood of $y_\theta$ in $\operatorname{int}C$ on which
$|\langle y_\theta-u,a_v^*\rangle|\le\theta$. It meets $D(A)$.
Use \eqref{eq:witness} at $(y_\theta,0)$ with $\varepsilon=\theta$.
For the resulting $(u,a^*)$, monotonicity with $(v,a_v^*)$
and \eqref{eq:ray-estimate} give
\[
\begin{aligned}
 -\theta&<\langle y_\theta-u,a^*\rangle\\
 &\le (1-\theta)\langle v-u,a_v^*\rangle
             +\theta r\langle x-u,a^*\rangle .
\end{aligned}
\]
Since $v-y_\theta=\theta(v-rx)$, this yields
\[
 \langle x-u,a^*\rangle
 >-\frac{2+|\langle v-rx,a_v^*\rangle|}{r}.
\]
The bound is independent of the neighborhood of $v$. The
consequence of \eqref{eq:crossing-bound} proved in Step~2 gives
$v\in D(B)$.

Choose $q_0\in B(v)$ and $0\ne n\in N_C(v)$, the latter by
separation. Since $D(B)\subseteq C$, maximality implies
$B+N_C=B$. Indeed, each point of the sum is monotonically related
to $B$, and the reverse inclusion follows by taking zero normals.
Thus $q_0+kn\in B(v)$ for $k\ge0$. Choose $w\in W$ with
$\langle w,n\rangle>0$. Then $s_W(q_0+kn)\to+\infty$,
contradicting \eqref{eq:crossing-bound} at $u=v$ with $a^*=a_v^*$.
This proves the claim.

We now have $b\notin\overline{D(A)\cap\operatorname{bd}C}$.
By \eqref{eq:crossing-in-B} and \eqref{eq:pair-test},
$b\notin\overline{D(A)\setminus C}$. Hence there is an open
convex neighborhood $U\subset O$ of $b$ with
\[
 \emptyset\ne U\cap D(A)\subseteq\operatorname{int}C .
\]
Nonemptiness follows from $b\in K$. Take $y=sx\in U$ with
$t<s<1$. Equations \eqref{eq:crossing-bound} and
\eqref{eq:ray-estimate} give
$\langle y-u,a^*\rangle\le sM_1$ on $\operatorname{Graph}(A|_U)$.
For $0\ne n\in N_C(b)$ we have $\langle b,n\rangle>0$ since
$0\in\operatorname{int}C$. Consequently
\[
 \langle y-u,n\rangle\ge (s/t-1)\langle b,n\rangle>0
 \quad (u\in U\cap D(A)).
\]
For large $M$ this contradicts \eqref{eq:witness} at $(y,Mn)$
in $U$, just as in Step~1. We have proved $x\in C$.

\medskip\noindent
\textit{Step 4. The local inequality for the sum.}
If $x\in\operatorname{int}C$, Step~1 and closedness of $K$ give
$x\in K$. Use \eqref{eq:witness} at $(x,0)$ in shrinking open
convex neighborhoods inside $V\cap\operatorname{int}C$, with
$\varepsilon\downarrow0$. The resulting points $u$ tend to $x$,
and for $q\in B(u)$ local equicontinuity gives
$\langle x-u,q\rangle\to0$. It follows that
\[
 \Phi(x,x^*)\ge -\varepsilon+\langle x-u,q\rangle
                      +\langle u,x^*\rangle
 \ \longrightarrow\ \langle x,x^*\rangle .
\]
If $x\in\operatorname{bd}C$, then $sx\in V\cap\operatorname{int}C$
for $0<s<1$. Since $(0,0)\in\operatorname{Graph}(S|_V)$,
monotonicity gives $\Phi(0,0)=0$. By convexity,
\[
 \Phi(sx,sx^*)\le s\Phi(x,x^*)+(1-s)\Phi(0,0)
 =s\Phi(x,x^*)<+\infty .
\]
Thus the interior argument applies at $(sx,sx^*)$ and gives
$\Phi(sx,sx^*)\ge s^2\langle x,x^*\rangle$. Combining these inequalities,
dividing by $s$, and letting $s\uparrow1$ gives
$\Phi(x,x^*)\ge\langle x,x^*\rangle$. This proves local NI for $S$.
Representability now gives identifiability and maximal monotonicity.

For \eqref{eq:sum-closure}, take $V=X$. Steps~1--3 show
$\operatorname{Pr}_X(\operatorname{dom}\varphi_S)\subseteq K\cap C$,
and $D(S)$ lies in that projection. For the reverse inclusion
after closure, for every $x\in K\cap C$ approach $x$ along the
segment from the qualification point. Each open radial point is in
$K\cap\operatorname{int}C$ and therefore in
$\overline{D(A)\cap\operatorname{int}C}\subseteq\overline{D(S)}$.
\end{proof}

For normal cones all boundary points belong to the domain.
The sufficiency assertion of \cite[Theorem~8]{VoiseiUnpublished}
then admits a converse, even with locatability as the conclusion.

\Needspace{9\baselineskip}
\begin{corollary}[The exact test for a fixed normal cone]
\label{cor:normal-and-full}
Let $X$ be a Hausdorff LCS and let $A$ be representable and
locally-NI. For a closed convex set $C$ with
$D(A)\cap\operatorname{int}C\ne\emptyset$ the following are equivalent.
\begin{enumerate}
\upshape
\item[(i)] $D(A)$ satisfies \eqref{eq:boundary-approximation} for $C$.
\item[(ii)] $A+N_C$ is identifiable.
\item[(iii)] $A+N_C$ is locatable.
\item[(iv)] $A+B$ is identifiable for every $B\in\mathfrak M(X)$
with $\overline{D(B)}=C$ that is locally equicontinuous on
$\operatorname{int}C$.
\end{enumerate}
If $X$ is barreled, the local equicontinuity requirement in
\textup{(iv)} may be replaced by $\operatorname{int}D(B)\ne\emptyset$.
\end{corollary}
\begin{proof}
For \textup{(i)}$\Rightarrow$\textup{(iv)}, the weak-star compactness
argument at the beginning of Theorem~\ref{thm:single-boundary-sum}
gives $\operatorname{int}C=\operatorname{int}D(B)$. Thus the
qualification holds and \eqref{eq:boundary-approximation} implies
\eqref{eq:pair-test}. Apply that theorem. Since $N_C$ is maximal
monotone and vanishes throughout $\operatorname{int}C$, taking
$B=N_C$ gives \textup{(iv)}$\Rightarrow$\textup{(ii)}.
Clearly \textup{(ii)} implies \textup{(iii)}.

Suppose \textup{(i)} fails. Choose
\[
 b\in\operatorname{bd}C\cap\overline{D(A)\setminus C},
 \qquad b\notin\overline{D(A)\cap\operatorname{bd}C},
\]
and an open convex neighborhood $V$ of $b$ disjoint from
$D(A)\cap\operatorname{bd}C$. Fix $a\in D(A)\cap\operatorname{int}C$.
Since $\overline{D(A)}$ is convex and contains $b$, the points of
$[a,b)$ close to $b$ lie in
$V\cap\operatorname{int}C\cap\overline{D(A)}$. Hence $V$ meets
$D(A)\cap\operatorname{int}C$ and so meets $D(A+N_C)$.
On the other hand, $V$ contains $w\in D(A)\setminus C$.
As $(A+N_C)|_V=A|_{V\cap\operatorname{int}C}$, any $p\in A(w)$
makes $(w,p)$ monotonically related to $(A+N_C)|_V$ by
monotonicity of $A$. But $w\notin D(A+N_C)$, contradicting
\textup{(iii)}. This proves necessity.
The last assertion follows from \cite[Theorem~2]{Voisei2016}.
\end{proof}

\Needspace{5\baselineskip}
\begin{corollary}[Confinement and open domains]\label{cor:open-domain}
Under the hypotheses of Theorem~\ref{thm:single-boundary-sum}
other than \eqref{eq:pair-test}, the conclusion holds if
$D(A)\subseteq C$ or if $D(B)$ is open. In particular, it holds
for a full-domain partner.
\end{corollary}
\begin{proof}
In the first case $D(A)\setminus C=\emptyset$. In the second,
$D(B)\cap\operatorname{bd}C=\emptyset$. Either makes the left
side of \eqref{eq:pair-test} empty.
\end{proof}

\Needspace{9\baselineskip}
\section{Universality and distinguished operators}
\label{sec:universality}

\begin{lemma}[Normal-cone stability]\label{lem:normal-stability}
On a Hausdorff LCS, every nonempty distinguished operator $A$
is representable and locally-NI, and $D(A)$ is thick. For any eligible closed convex
$C$, the operator $A+N_C$ is itself distinguished.
\end{lemma}
\begin{proof}
Taking $C=X$ gives maximal monotonicity. If $V$ is open convex,
$a\in D(A)\cap V$, and $(x,x^*)$ is monotonically related to $A|_V$
with $x\in V$, take a closed convex tube $L\subset V$ with
$[a,x]\subset\operatorname{int}L$. Indeed, take
$L=[a,x]+W$ with $W$ a sufficiently small closed convex
zero-neighborhood. Compactness of $[a,x]$ ensures both closedness
of $L$ and the possibility of choosing $W$ with $L\subseteq V$.
Since
$\langle x-u,n\rangle\le0$ for $u\in L$ and $n\in N_L(u)$,
$(x,x^*)$ is monotonically related to $A+N_L$ and hence belongs
to that sum. As $x\in\operatorname{int}L$ we have $x^*\in A(x)$.
This proves identifiability and gives the local condition.

Fix an eligible $C$ and $a\in D(A)\cap\operatorname{int}C$.
If $F$ is closed convex and
$w\in D(A)\cap C\cap\operatorname{int}F$, the points
$(1-s)a+sw$, $s<1$ sufficiently close to $1$, lie in
$\operatorname{int}C\cap\operatorname{int}F\cap\overline{D(A)}$
by convexity of $\overline{D(A)}$. Hence
$D(A)$ meets $\operatorname{int}(C\cap F)$. The normal-cone
sum formula gives
\[
 (A+N_C)+N_F=A+N_{C\cap F}\in\mathfrak M(X).
\]
This proves that $A+N_C$ is distinguished. The first paragraph
then applies to $A+N_C$, which is therefore identifiable.
Corollary~\ref{cor:normal-and-full} gives
\eqref{eq:boundary-approximation} for $D(A)$ at every eligible
$C$. Lemma~\ref{thm:boundary-thickness} yields thickness.
\end{proof}

The next theorem restates the universality result announced in
\cite{Voisei2015Congress}. Its earlier formulation in terms of
identifiability, locatability, and thickness is given in
\cite[Theorem~36]{VoiseiUnpublished}.
The connection with the sum theorem was also recorded in
\cite[Theorem~11]{Voisei2020Sums}.

\Needspace{5\baselineskip}
\begin{theorem}[Universality]\label{univers-dist}
Let $X$ be a barreled LCS and let $A:X\rightrightarrows X^*$.
The following are equivalent.
\begin{enumerate}
\upshape
\item[(i)] $A$ is representable and locally-NI, and $D(A)$
satisfies \eqref{eq:boundary-approximation} for every closed convex
$C$ such that $D(A)\cap\operatorname{int}C\ne\emptyset$.
\item[(ii)] $A$ is distinguished.
\item[(iii)] $A+B\in\mathfrak M(X)$ for every $B\in\mathfrak M(X)$
such that $\overline{D(B)}$ is convex and
$D(A)\cap\operatorname{int}D(B)\ne\emptyset$.
\end{enumerate}
Moreover, every sum in \textup{(iii)} is itself distinguished.
The equivalence of \textup{(i)} and \textup{(ii)} holds in every
Hausdorff LCS.
If $D(A)=\emptyset$, the statements about locality, boundary
approximation, and eligible perturbations are understood vacuously.
\end{theorem}
\begin{proof}
If $D(A)=\emptyset$ the local and universal conditions are
vacuous, and the empty graph is represented by
$1+\iota_{\{(0,0)\}}$. Otherwise, Lemmas~\ref{lem:normal-stability} and
\ref{thm:boundary-thickness} give \textup{(ii)}$\Rightarrow$\textup{(i)},
and Corollary~\ref{cor:normal-and-full} with $V=X$ in the definition
of identifiability gives \textup{(i)}$\Rightarrow$\textup{(ii)}
on any Hausdorff LCS. In the barreled case, \textup{(i)} implies
\eqref{eq:pair-test} with $C=\overline{D(B)}$, and
Theorem~\ref{thm:single-boundary-sum} gives \textup{(iii)}. Testing \textup{(iii)} with
$B=N_C$ gives \textup{(ii)}.

To prove stability of the sum, let $F$ be closed convex with
$w\in D(A+B)\cap\operatorname{int}F$. Put $C=\overline{D(B)}$.
By \cite[Theorem~2]{Voisei2016}, $\operatorname{int}D(B)=\operatorname{int}C$.
Choose $a\in D(A)\cap\operatorname{int}D(B)$. Since $C$ is convex,
$a\in\operatorname{int}C$, and $w\in C$, the open segment from
$a$ to $w$ lies in $\operatorname{int}C$. It also lies in
$\overline{D(A)}$ by convexity and enters $\operatorname{int}F$
near $w$. By density, there is a point of $D(A)$ in the open set
$\operatorname{int}D(B)\cap\operatorname{int}F$.
This point makes $F$ eligible for $A$ and belongs to
$D(A+N_F)\cap\operatorname{int}D(B)$. By
Lemma~\ref{lem:normal-stability}, $A+N_F$ is distinguished.
Apply \textup{(ii)}$\Rightarrow$\textup{(iii)} to $A+N_F$ and $B$
to obtain $(A+B)+N_F\in\mathfrak M(X)$.
\end{proof}

\Needspace{5\baselineskip}
\begin{remark}
For a nonempty $A$, the intrinsic condition in
Theorem~\ref{univers-dist} has two equivalent formulations.
One requires monotonicity, identifiability, and a thick domain.
The other requires representability, locatability, and a thick
domain. Barreledness enters the general sum result only through
local equicontinuity of the second summand.
\end{remark}

\Needspace{5\baselineskip}
\begin{corollary}[Universality for full-domain perturbations]
On a barreled LCS, $A$ is monotone and identifiable if and only
if $A+B$ is monotone and identifiable for every
$B\in\mathfrak M(X)$ with $D(B)=X$.
\end{corollary}
\begin{proof}
For nonempty $A$, use Corollary~\ref{cor:open-domain} and
the equivalence between monotone identifiability and representable
local NI. The empty-domain case is vacuous on both sides.
The converse follows by choosing the full-domain zero operator.
\end{proof}

\Needspace{5\baselineskip}
\begin{remark}[The original two-part reduction]
The earlier manuscript separated the unrestricted sum assertion
into two tests, one for $D(A)\subseteq\overline{D(B)}$ and the other
for normal cones \cite[Theorem~1 and Remark~25]{VoiseiUnpublished}.
Here the unrestricted assertion quantifies over \emph{both}
maximal monotone summands under \eqref{eq:qualification} with
$\overline{D(B)}$ convex. It implies both tests. Conversely, take
$C=\overline{D(B)}$ and apply the normal-cone test to the pair
$(A,N_C)$. The domain of $A+N_C$ is $D(A)\cap C$, so the interior
qualification is unchanged. Apply the confined-domain test to
$A+N_C$ and $B$, and use $B+N_C=B$ to recover $A+B$.
Theorem~\ref{univers-dist} shows that for a fixed $A$ the
normal-cone test alone suffices.
\end{remark}

\section{Independence of the local and geometric conditions}
\label{sec:examples}

We use $\mathbb N=\{1,2,\ldots\}$, $\mathbb N_0=\mathbb N\cup\{0\}$
and $z_+=\max\{z,0\}$. The coordinate vector $e_{j,k}$ is regarded
as an element of either $c_0(I)$ or $\ell^1(I)$, as appropriate.
Since $I=\mathbb N_0\times\mathbb N$ is countably infinite,
reindexing identifies $c_0(I)$ isometrically with $c_0$.
The first example removes just one scalar value from a family of
dense affine fibres. In the second, two scalar coordinates allow
the domain to be path-connected in every open convex set it meets.

\Needspace{5\baselineskip}
\begin{example}[The boundary condition cannot be omitted]
\label{ex:boundary-condition-halfspace}
There exist a single-valued maximal monotone identifiable operator
$A:c_0\rightrightarrows\ell^1$ with $\overline{D(A)}=c_0$ and a
closed half-space $C$ such that
\[
D(A)\cap\operatorname{int}C\neq\emptyset,\qquad
D(A)\cap\operatorname{bd}C=\emptyset,
\qquad A+N_C\notin\mathfrak{M}(c_0).
\]
We use the block maps and cutoff curve of
\cite[Definitions~6--8]{Yang2026}. Yang's curve of block sums is
$(\operatorname{sgn}t,\omega_{|t|-1})$ for $|t|>1$. We take
$(0,\omega_{|t|})$ for $t\ne0$. Only the scalar value $t=0$
is lost. The proof below establishes the local graph condition
directly.

Let $I=\mathbb N_0\times\mathbb N$, $X=c_0(I)$, and
$X^*=\ell^1(I)$. For $a\in X^*$, set
\[
(ma)_j=\sum_{k\geq1}a_{j,k},
\qquad
(Ea)_{j,k}=a_{j,k}+2\sum_{l>k}a_{j,l}.
\]
Put
\[
g=e_{0,1}-e_{0,2},\qquad h=Eg=-e_{0,1}-e_{0,2},
\qquad r(a)=\langle h,a\rangle,
\]
\[
La=-Ea+r(a)h,
\qquad K=\ker m\cap\ker r .
\]
The estimates $\|ma\|_1\leq\|a\|_1$ and
$\|Ea\|_\infty\leq 2\|a\|_1$ show that $m$ and $E$ are bounded.
The inclusion $Ea\in c_0(I)$ follows by approximating $a$ by finitely
supported vectors. In one block the diagonal terms in
$\langle Ea,p\rangle+\langle Ep,a\rangle$ are
$2a_{j,k}p_{j,k}$. Each off-diagonal product also occurs with
coefficient two. Absolute convergence permits regrouping, so
\begin{equation}\label{eq:boundary-example-block}
\langle Ea,p\rangle+\langle Ep,a\rangle
=2(ma,mp)_{\ell^2}.
\end{equation}
In particular, since $mg=0$ and $r(g)=0$,
\begin{equation}\label{eq:boundary-example-height}
\langle La,g\rangle=r(a).
\end{equation}

We call $\langle x,g\rangle$ the \emph{height} of $x$. Thus $La$
has height $r(a)$. The annihilator of $K$ in $X$ is $\mathbb Rh$. Indeed, testing an
annihilator against $e_{j,k}-e_{j,l}$ forces it to be constant
in each block $j\geq1$ and on the tail $k\geq3$ of block $0$.
These constants are zero because the annihilator belongs to $c_0(I)$.
Testing against $g\in K$ makes the first two coordinates of block $0$
equal. The converse follows from $r|_K=0$.

Define $F:\mathbb R\to\ell^2(\mathbb N_0)$ and $A$ by
\[
F(t)_0=0,\qquad
F(t)_n=\frac{(1-|t|n^{1/4})_+}{4n}\quad(n\geq1),
\]
\[
\operatorname*{Graph} A=\{(La,a): ma=F(r(a))\}.
\]
The estimate
\[
\|F(t)-F(s)\|_2^2
\leq \frac{|t-s|^2}{16}\sum_{n\geq1}n^{-3/2}
\leq \frac{3}{16}|t-s|^2
\]
follows from $||t|-|s||\le |t-s|$ and
$\sum_{n\ge1}n^{-3/2}\le1+\int_1^\infty r^{-3/2}\,dr=3$.
For $t\ne0$ the sequence $F(t)$ has finite support, and
\[
a^t=-t e_{0,1}+t e_{0,3}+\sum_{n\geq1}F(t)_n e_{n,1}
\]
satisfies $r(a^t)=t$ and $ma^t=F(t)$. In contrast, $F(0)\notin\ell^1$,
so no graph point has height $0$.

\smallskip
\noindent\textit{Monotonicity and density of the domain.}
For $(La,a),(Lb,b)\in\operatorname*{Graph} A$,
\[
\langle La-Lb,a-b\rangle
=|r(a)-r(b)|^2-\|F(r(a))-F(r(b))\|_2^2\geq0.
\]
For $k\in K$, \eqref{eq:boundary-example-block} gives
$\langle Lk,p\rangle=\langle Ep,k\rangle$. Thus $p$ annihilates
$LK$ if and only if $Ep\in\mathbb Rh$. To see that $E$ is injective,
suppose $Ea=0$. The block tails $S_{j,k}=\sum_{l\geq k}a_{j,l}$
satisfy $S_{j,k}+S_{j,k+1}=0$ and tend to zero as $k\to\infty$.
Hence $a=0$. If $La=Lb$, \eqref{eq:boundary-example-height}
gives $r(a)=r(b)$, whence $Ea=Eb$ and $a=b$. Thus $A$ is
single-valued on its domain.
Since $Eg=h$, the annihilator of $LK$ in $X^*$ is
$\mathbb Rg$, and $\overline{LK}=\ker g$. It follows that, for $t\ne0$,
\begin{equation}\label{eq:boundary-example-fibre}
\overline{\{La:r(a)=t,\ ma=F(t)\}}
=\overline{La^t+LK}
=\{x\in X:\langle x,g\rangle=t\}.
\end{equation}
Consequently $\overline{D(A)}=X$ and $D(A)\cap\ker g=\emptyset$.

\smallskip
\noindent\textit{Identification.}
Let $V\subset X$ be open and convex with $V\cap D(A)\ne\emptyset$.
Suppose that $(x,p)\in V\times X^*$ is monotonically related to
$A|_V$. Fix $(La_0,a_0)\in\operatorname*{Graph}(A|_V)$ and
$\delta>0$ such that $B(La_0,\delta)\subset V$. For $k\in K$
and $|\theta|\|Lk\|<\delta$, we have
\[
0\leq
\langle x-L(a_0+\theta k),p-a_0-\theta k\rangle
=\langle x-La_0,p-a_0\rangle-\theta\langle x+Ep,k\rangle.
\]
Using both signs of $\theta$ shows that
\[
|\langle x+Ep,k\rangle|
\leq \frac{2\langle x-La_0,p-a_0\rangle}{\delta}\,\|Lk\|
\qquad(k\in K).
\]
For $Lk\ne0$ take $\theta=\pm\delta/(2\|Lk\|)$. If $Lk=0$,
let $|\theta|\to\infty$. Thus the assignment
$Lk\mapsto\langle x+Ep,k\rangle$ defines a bounded linear
functional on $LK$, even though $LK$ need not be closed.
The Hahn--Banach theorem gives $q\in X^*$ such that
$\langle x+Ep,k\rangle=\langle Lk,q\rangle=\langle Eq,k\rangle$
for all $k\in K$. Hence $x=-Eb+vh$ for $b=p-q$ and $v\in\mathbb R$.
Set $u=\langle x,g\rangle=r(b)$.

Choose nonzero $t_n\to u$ and fix $e\in X$ with $\langle e,g\rangle=1$.
The point $x+(t_n-u)e$ has height $t_n$, so by
\eqref{eq:boundary-example-fibre} we can choose $a_n$ with
\[
 r(a_n)=t_n,\qquad ma_n=F(t_n),\qquad
 \|La_n-x-(t_n-u)e\|<1/n.
\]
In particular, $La_n\to x$.
For large $n$, $La_n\in V$. To expand the polar inequality, write
$x-La_n=-E(b-a_n)+(v-t_n)h$. By
\eqref{eq:boundary-example-block},
\[
\begin{aligned}
0&\le \langle x-La_n,p-a_n\rangle\\
 &=\langle x-La_n,b-a_n\rangle+\langle x-La_n,p-b\rangle\\
 &=(t_n-u)(t_n-v)-\|F(t_n)-mb\|_2^2
   +\langle x-La_n,p-b\rangle .
\end{aligned}
\]
The last term tends to zero because $p-b$ is fixed.
Continuity of $F$ in $\ell^2$ gives $mb=F(u)$, so $u\ne0$
since $mb\in\ell^1$. Put $a=b+(u-v)g$. Then $r(a)=u$,
$ma=F(u)$ and
$La=-Eb-(u-v)h+uh=x$.
This proves $x\in D(A)$.

We can now use $(x,a)$ in place of $(La_0,a_0)$. The constant term
$\langle x-La_0,p-a_0\rangle$ is then zero, so
$x+Ep\in\mathbb Rh$. Write $x=-Ep+wh$. Pairing with $g$ gives $r(p)=u$.
For every $t\ne0$ sufficiently close to $u$, the hyperplane
of height $t$ meets $V$ at $x+(t-u)e$. By
\eqref{eq:boundary-example-fibre} it contains $Ld\in V$ with
$r(d)=t$, $md=F(t)$. Testing against $(Ld,d)$ gives
\[
0\leq (t-u)(t-w)-\|F(t)-mp\|_2^2 .
\]
Taking $t\to u$ yields $mp=F(u)$. Also $(t-u)(t-w)\ge0$.
Letting $t\downarrow u$ gives $w\le u$, while letting
$t\uparrow u$ gives $w\ge u$. Thus $x=Lp$ and $(x,p)\in\operatorname*{Graph} A$.
This proves identifiability. Taking $V=X$ gives maximal
monotonicity, so $A$ is representable and locally-NI.
In fact, the argument used only openness of $V$, and hence
every nonempty open set identifies $A$.

\smallskip
\noindent\textit{Failure of \textup{(B)} and of maximality of the sum.}
Let $C=\{x\in X:\langle x,g\rangle\leq0\}$. The negative fibres
give $D(A)\cap\operatorname{int}C\ne\emptyset$, and
\eqref{eq:boundary-example-fibre} gives
\[
\operatorname{bd}C\cap\overline{D(A)\setminus C}
=\ker g,
\qquad
\overline{D(A)\cap\operatorname{bd}C}=\emptyset.
\]
Since $N_C(x)=\{0\}$ on $\operatorname{int}C$ and $D(A)$ misses
$\operatorname{bd}C$, we have
\[
\operatorname*{Graph}(A+N_C)
=\{(x,a)\in\operatorname*{Graph} A:\langle x,g\rangle<0\}.
\]
This is a proper restriction of the monotone operator $A$.

We can compute the Fitzpatrick gap at every omitted graph point.
Fix $(x,p)=(Lp,p)$ with $mp=F(t)$ and $t=r(p)>0$. For
$(y,q)=(Lq,q)$ on the graph of $A+N_C$, put $s=-r(q)>0$.
Since $F$ is even,
\[
 \langle x-y,p-q\rangle=(t+s)^2-\|F(t)-F(s)\|_2^2 .
\]
Both $F(0)-F(t)$ and $F(0)-F(s)$ are coordinatewise nonnegative.
Consequently
\[
 \|F(t)-F(s)\|_2^2
 \le \|F(t)-F(0)\|_2^2+\|F(s)-F(0)\|_2^2
 \le \|F(t)-F(0)\|_2^2+\tfrac{3}{16}s^2 .
\]
The infimum of the pairing is therefore its limit as $s\downarrow0$,
since every negative height occurs. By \eqref{eq:gap},
\[
 \langle x,p\rangle-\varphi_{A+N_C}(x,p)
 =t^2-\|F(t)-F(0)\|_2^2\ge\tfrac{13}{16}t^2>0 .
\]
Here $D(N_C)=C$, so \eqref{eq:pair-test} reduces to
\eqref{eq:boundary-approximation}. Even density of $D(A)$
cannot replace this hypothesis.
\end{example}

\Needspace{5\baselineskip}
\begin{remark}[Two partners with the same domain closure]
\label{rem:barrier}
Keep $A$, $C$ and $g$ from Example~\ref{ex:boundary-condition-halfspace}.
Define
\[
 f(x)=
 \begin{cases}
 -\log(-\langle x,g\rangle),&\langle x,g\rangle<0,\\
 +\infty,&\langle x,g\rangle\ge0 .
 \end{cases}
\]
This function is proper, lower semicontinuous and convex. Its
subdifferential $B=\partial f$ is maximal monotone
\cite{Rockafellar1970Subdiff}, with
\[
 D(B)=\operatorname{int}C,\qquad
 B(x)=\{-g/\langle x,g\rangle\}\quad(x\in D(B)).
\]
Thus $\overline{D(B)}=D(N_C)=C$ and even
$D(A+B)=D(A+N_C)$. Nevertheless $A+B$ is identifiable and maximal
monotone by Corollary~\ref{cor:open-domain}. The condition
\eqref{eq:boundary-approximation} fails for this same $A$ and $C$.
Consequently the restriction to $D(B)$ in \eqref{eq:pair-test}
strictly weakens the sufficient condition for an individual pair.
\end{remark}

\Needspace{5\baselineskip}
\begin{example}[An almost convex domain without local NI]
\label{ex:thick-without-lni}
There exists a single-valued maximal monotone operator
$A:c_0\rightrightarrows\ell^1$ whose domain is almost convex
in the sense of Proposition~\ref{prop:almost-convex} and whose
domain closure is a closed half-space, but which fails
\eqref{eq:locally-ni}. For this operator the sum with the normal
cone to a closed strip fails to be maximal monotone. Together with
Example~\ref{ex:boundary-condition-halfspace}, this proves that
thickness and local NI are independent even for maximal monotone
operators on $c_0$.

\medskip
\noindent\textit{The block coordinates.}
Use $X=c_0(\mathbb N_0\times\mathbb N)$, $X^*=\ell^1(\mathbb N_0\times
\mathbb N)$, and the maps $m,E$ from
Example~\ref{ex:boundary-condition-halfspace}. For $i=0,1$ put
\[
g_i=e_{i,1}-e_{i,2},\qquad h_i=Eg_i=-e_{i,1}-e_{i,2},\qquad
r_i(p)=\langle h_i,p\rangle .
\]
Write $r=(r_0,r_1)$, $Sx=(\langle x,g_0\rangle,\langle x,g_1\rangle)$,
and $K_0=\ker m\cap\ker r$. For $p\in X^*$ and $v=(v_0,v_1)\in\mathbb R^2$
set $x=-Ep+v_0h_0+v_1h_1$. By
\eqref{eq:boundary-example-block}, $mg_i=0$ and
$\langle h_i,g_j\rangle=0$, so
\begin{equation}\label{eq:thick-without-lni-reduced}
Sx=r(p),\qquad \langle x,p\rangle=r(p)\cdot v-\|mp\|_2^2.
\end{equation}
We call $(s,v,w)=(Sx,v,mp)$ the reduced coordinates of $(x,p)$.
Every such triple with $s,v\in\mathbb R^2$ and
$w\in\ell^1(\mathbb N_0)$ is realized. In blocks $i=0,1$ use $p_{i,1}=-s_i$, $p_{i,2}=0$, $p_{i,3}=w_i+s_i$,
and put the remaining block masses in their first coordinates.
In particular, \eqref{eq:thick-without-lni-reduced} also computes the
coupling of the difference of any two lifted pairs.

\medskip
\noindent\textit{Definition and monotonicity.}
For $s=(t,u)$ with $t>0$ let
\[
B(u)=(|u|-1)_+,\qquad
V(t,u)=(t,u)+\nabla\!\left(\frac{B(u)^2}{t}\right).
\]
Set $F_0(t)=F_1(t)=0$ and, for $n\ge1$ and $t\ge0$, let
\[
F_{n+1}(t)=\frac{(1-n^{1/4}t)_+}{4n}.
\]
The graph of $A$ consists of \emph{all} lifted pairs with reduced
coordinates
\[
(s,V(t,u),F(t)),\qquad s=(t,u),\quad t>0,\quad u\in\mathbb R.
\]
Equivalently, $p\in A(x)$ if $s=Sx=(t,u)$ with $t>0$,
$mp=F(t)$ and $x=-Ep+V_0(s)h_0+V_1(s)h_1$. Thus $Sx$
determines $V(s)$, and injectivity of $E$ gives uniqueness of
$p$. The sequence $F(t)$ has finite support for $t>0$, whereas
$F(0)\in\ell^2\setminus\ell^1$. Directly,
\[
\begin{aligned}
\sup_{t\ge0}\|F(t)\|_2^2
&\le\frac1{16}\sum_{n\ge1}n^{-2}<1,\\
\|F(t)-F(t')\|_2^2
&\le \frac{|t-t'|^2}{16}\sum_{n\ge1}n^{-3/2}\le |t-t'|^2.
\end{aligned}
\]
The function $B(u)^2/t$ is convex and continuously differentiable
on $t>0$. Indeed, the quadratic perspective $q^2/t$ is convex and
nondecreasing in $q\ge0$, and $B$ is nonnegative and convex.
At $u=\pm1$ the one-sided derivatives of $B^2$ agree and vanish.
With $\operatorname{sgn}(0)=0$, the explicit formula is
\[
 V(t,u)=\bigl(t-B(u)^2/t^2,\ u+2B(u)\operatorname{sgn}(u)/t\bigr).
\]
Monotonicity of the gradient of a differentiable convex function
therefore gives, for two graph points,
\[
(s-s')\cdot(V(s)-V(s'))\ge\|s-s'\|_2^2
\ge\|F(t)-F(t')\|_2^2,
\]
and \eqref{eq:thick-without-lni-reduced} gives monotonicity.

\medskip
\noindent\textit{Maximality.}
The annihilator of $K_0$ in $X$ is
$\operatorname{span}\{h_0,h_1\}$. Indeed, for each block, testing
coordinate differences in $K_0$ gives constancy on that block,
except that in blocks $0,1$ the first two coordinates are equal
to one another and the tail is constant. The block constants and
tail constants vanish because the annihilator vector lies in $c_0$.

The graph is invariant under addition of $\theta(-Ek,k)$
for every $k\in K_0$ and $\theta\in\mathbb R$.
Let $(x,p)$ be monotonically related to the graph. Testing these
translates of one graph point $(y,q)$ and using
$\langle Ek,k\rangle=0$, the coefficient of $\theta$ must vanish.
That coefficient is
\[
\langle Ek,p-q\rangle-\langle x-y,k\rangle
=-\langle x+Ep,k\rangle,
\]
where the last equality uses \eqref{eq:boundary-example-block}
and $y+Eq\in\operatorname{span}\{h_0,h_1\}$. Hence $(x,p)$
has reduced coordinates $(s_*,v_*,w_*)$ with $w_*\in\ell^1$.
Writing $s_*=(a,b)$, the polar inequalities become
\begin{equation}\label{eq:thick-without-lni-polar}
((t,u)-s_*)\cdot(V(t,u)-v_*)-\|F(t)-w_*\|_2^2\ge0
\qquad(t>0,\ u\in\mathbb R).
\end{equation}
If $a>0$, testing $(t,u)=s_*$ gives $w_*=F(a)$.
Testing $s=s_*+\varepsilon d$ for every $d\in\mathbb R^2$ and
$\varepsilon>0$ sufficiently small, dropping the nonpositive
square term, dividing by $\varepsilon$ and letting
$\varepsilon\downarrow0$ gives
$d\cdot(V(s_*)-v_*)\ge0$. Hence $v_*=V(s_*)$ and $(x,p)\in\operatorname*{Graph}A$.

If $a=0$, take $u=b$ and $t\downarrow0$. When $|b|\le1$
the left-hand side tends to $-\|F(0)-w_*\|_2^2<0$ because
$F(0)\notin\ell^1$. When $|b|>1$ it tends to $-\infty$, since the first component
of $V(t,b)$ is $t-B(b)^2/t^2$.
If $a<0$, take $u=2$. Then
$V(t,2)=(t-1/t^2,2+2/t)$, and multiplying the left-hand
side of \eqref{eq:thick-without-lni-polar} by $t^2$ and letting
$t\downarrow0$ gives $a<0$. Both exterior cases are impossible.

\medskip
\noindent\textit{The domain is almost convex.}
Write $\Omega=(0,\infty)\times\mathbb R$. For $s=(t,u)\in\Omega$
define
\[
\begin{aligned}
 p(s)&=-t e_{0,1}+t e_{0,3}-u e_{1,1}+u e_{1,3}
             +\sum_{j\ge2}F_j(t)e_{j,1},\\
 z(s)&=-Ep(s)+V_0(s)h_0+V_1(s)h_1 .
\end{aligned}
\]
Then $r(p(s))=s$, $mp(s)=F(t)$, and $Sz(s)=s$. The sum is
locally finite for $t>0$, so $p$ is norm-continuous into $\ell^1$
and $z$ is norm-continuous into $X$. With $M=EK_0$ we have
\begin{equation}\label{eq:affine-fibres}
 D(A)\cap S^{-1}(s)=z(s)+M,\qquad \overline M=\ker S .
\end{equation}
Indeed, all choices of the dual component are $p(s)+K_0$.
A functional $q$ annihilates $EK_0$ if and only if $Eq$
annihilates $K_0$, by \eqref{eq:boundary-example-block}.
This means $Eq\in\operatorname{span}\{h_0,h_1\}$, or equivalently
$q\in\operatorname{span}\{g_0,g_1\}$ by injectivity of $E$.
Hahn--Banach gives the second equality in \eqref{eq:affine-fibres}.
Consequently $D(A)$ is dense in $S^{-1}(\Omega)$ and
\[
 \overline{D(A)}=\{x\in X\mid\langle x,g_0\rangle\ge0\}.
\]

Take $x_0,x_1\in D(A)$ and $\varepsilon>0$. For $0\le\lambda\le1$
write
\[
 x_\lambda=(1-\lambda)x_0+\lambda x_1,\qquad
 s_\lambda=Sx_\lambda,\qquad d(\lambda)=x_\lambda-z(s_\lambda).
\]
Convexity of $\Omega$ ensures $s_\lambda\in\Omega$ throughout.
The continuous function $d$ takes values in $\ker S$, with
$d(0),d(1)\in M$. There is a continuous piecewise affine map
$m_\varepsilon:[0,1]\to M$ agreeing with $d$ at the endpoints
and satisfying $\|m_\varepsilon-d\|_\infty<\varepsilon$.
Indeed, subdivide $[0,1]$ so that the oscillation of $d$ on each
subinterval is less than $\varepsilon/2$. Approximate its values
at the interior nodes by elements of $M$ within $\varepsilon/2$
and interpolate linearly, keeping the endpoint values fixed.
The triangle inequality gives the uniform estimate.
By \eqref{eq:affine-fibres},
\[
 \gamma(\lambda)=z(s_\lambda)+m_\varepsilon(\lambda)
 \in D(A),\qquad
 \|\gamma(\lambda)-x_\lambda\|<\varepsilon .
\]
This is a path in $D(A)$ from $x_0$ to $x_1$ in the prescribed
tube. Proposition~\ref{prop:almost-convex} gives almost convexity
and hence thickness.

The domain itself is nonconvex. Take $s_-=(1/2,0)$, $s_+=(3/2,0)$
and $s=(1,0)$. If $(z(s_-)+z(s_+))/2$ belonged to $D(A)$, its
dual value would be $(p(s_-)+p(s_+))/2$ by injectivity of $E$,
since $V(t,0)=(t,0)$. Its block sum at index $2$ would be
$(F_2(1/2)+F_2(3/2))/2=1/16$, whereas $F_2(1)=0$.

\medskip
\noindent\textit{Failure of local NI.}
Let $U=\{x:|\langle x,g_1\rangle|<1\}$. Use the comparison pair
$p_*=e_{0,1}-e_{0,3}$, $x_*=-Ep_*-2h_0$, whose reduced coordinates
are $((-1,0),(-2,0),0)$. Then $x_*\in U$ and $U\cap D(A)\ne\varnothing$.
For $t>0$ and $|u|\le1$, we have $B(u)=0$ and
$(B^2)'(u)=0$, including at $u=\pm1$. Thus both partial derivatives
of $B(u)^2/t$ vanish there and $V(t,u)=(t,u)$.
For a graph point $(y,q)$ with $y\in U$ and $Sy=(t,u)$,
\eqref{eq:thick-without-lni-reduced} gives
\[
\langle x_*-y,p_*-q\rangle
=(t+1)(t+2)+u^2-\|F(t)\|_2^2\ge1 .
\]
The infimum of this pairing is exactly $2-\|F(0)\|_2^2$.
Indeed, $\|F(t)\|_2\le\|F(0)\|_2$ and the bound is approached
with $u=0$ and $t\downarrow0$. Since $\langle x_*,p_*\rangle=2$,
\eqref{eq:gap} gives
\[
 \varphi_{A|_U}(x_*,p_*)=\|F(0)\|_2^2
 =\frac{\pi^2}{96}<\langle x_*,p_*\rangle .
\]
In fact, put $C=\{x\mid |\langle x,g_1\rangle|\le1\}$.
Then $x_*\in\operatorname{int}C=U$ and $D(A)$ meets $U$.
The same estimate holds for $y\in D(A)\cap C$, since
$V(t,u)=(t,u)$ throughout the closed strip. For every $n\in N_C(y)$,
\[
 \langle x_*-y,p_*-q-n\rangle
 \ge\langle x_*-y,p_*-q\rangle\ge1 .
\]
Thus $(x_*,p_*)$ is monotonically related to $A+N_C$, while
$\langle x_*,g_0\rangle=-1$ excludes $x_*$ from the domain.
Here \eqref{eq:boundary-approximation} holds for every eligible
closed convex set, yet even this normal-cone sum is nonmaximal.
\end{example}

\Needspace{10\baselineskip}
\section{Classes of distinguished operators}

\subsection{Geometric criteria}

A point $a\in S$ is a \emph{connected center} of $S$ if for every
$u\in S$ and every zero-neighborhood $U$ there exists a continuous
path from $a$ to $u$ in $S\cap([a,u]+U)$. Write
$\operatorname{ccen}S$ for the set of such points. A star center
is a connected center, by taking the segment itself.

\Needspace{5\baselineskip}
\begin{corollary}[Connected centers]
Let $C$ be closed and convex.
If $\operatorname{ccen}S\cap\operatorname{int}C\ne\emptyset$, then
$S$ satisfies \eqref{eq:boundary-approximation} for $C$. In
particular, in Theorem~\ref{thm:single-boundary-sum}, the boundary
assumption holds if
$\operatorname{ccen}D(A)\cap\operatorname{int}D(B)\ne\emptyset$.
\end{corollary}
\begin{proof}
Fix $a\in\operatorname{ccen}S\cap\operatorname{int}C$ and
$u\in S\setminus C$. For each zero-neighborhood $U$, the path
in $S\cap([a,u]+U)$ contains a point $b_U$ of $\operatorname{bd}C$.
As $U$ shrinks, choose $z_U\in[a,u]$ with $b_U-z_U\in U$.
A subnet of $z_U$ converges by compactness, and $b_U$ has the
same limit. Since $\operatorname{bd}C$ is closed and the crossing
of $[a,u]$ with $\operatorname{bd}C$ is unique, the limit is that
crossing. Apply Lemma~\ref{thm:boundary-thickness}.
\end{proof}

\Needspace{5\baselineskip}
\begin{proposition}[Almost convexity]\label{prop:almost-convex}
The following conditions on a subset $S$ of a Hausdorff LCS
are equivalent \cite[Section~5.4]{VoiseiC5}.
\begin{enumerate}
\upshape
\item[(i)] Every point of $S$ is a connected center of $S$.
\item[(ii)] Every nonempty intersection of $S$ with an open convex set
is path-connected.
\item[(iii)] $\overline S$ is convex, and each point of
$\overline S$ has arbitrarily small open neighborhoods $W$
for which $W\cap S$ is path-connected.
\end{enumerate}
A set with these properties is called \emph{almost convex}.
Every almost convex set is thick. Every nearly solid or convex
set is almost convex.
\end{proposition}

\begin{proof}
If $a,u\in S\cap V$ with $V$ open convex, a sufficiently thin
tube about the compact segment $[a,u]$ is contained in $V$.
Thus (i) implies (ii). Conversely, apply (ii) to such open
convex tubes. Also, (i) implies thickness by the connected-center
crossing argument, and thickness implies convexity of $\overline S$.
Condition (ii) gives the neighborhood requirement in (iii) by
taking a base of open convex neighborhoods at each point of
$\overline S$.

To prove (iii)$\Rightarrow$(ii), fix an open convex $V$ meeting $S$.
For any $x\in\overline S\cap V$, choose a neighborhood $W\subset V$
as in (iii). Its nonempty trace $W\cap S$ lies in one path
component of $S\cap V$. The component is independent of $W$ because
the intersection of two such neighborhoods is a neighborhood of
$x$ and hence meets $S$. The component so assigned is locally constant
on $\overline S\cap V$, by using smaller neighborhoods inside $W$.
Since $\overline S\cap V$ is convex and hence connected, there is
only one assigned component. Each point of $S\cap V$ lies in it.
This proves (ii).

For a nearly solid $S$, an open convex $V$ meeting $S$ meets
$\operatorname{int}S$ by density. Fix a point of
$V\cap\operatorname{int}S$. The segment from that point to any
point of $V\cap S$ is contained in $V\cap S$, since all points
before the endpoint lie in the convex interior of $S$.
Thus (ii) holds. For convex $S$ it is immediate.
\end{proof}

\Needspace{5\baselineskip}
\begin{remark}
In the earlier manuscript, \emph{locally pathwise-connected}
meant the convex-neighborhood condition above
\cite[Section~2]{VoiseiUnpublished}. Local path-connectedness
in the usual topological sense is not sufficient for thickness.
For example, in $\mathbb R^2$ take the union of the two vertical
segments from $(-1,0)$ to $(-1,1)$ and from $(1,0)$ to $(1,1)$
and the horizontal segment joining their upper endpoints.
This set is path-connected and locally path-connected, but
the segment between its lower endpoints crosses the boundary
of $\{(x,y):x\le0\}$ at $(0,0)$, whereas the set meets that
boundary only at $(0,1)$. No path between the lower
endpoints can stay within distance $1/2$ of their segment.
\end{remark}

\Needspace{9\baselineskip}
\subsection{Normal cones, affine operators, and subdifferentials}

\begin{proposition}\label{prop:examples}
Let $X$ be a Hausdorff LCS.
\begin{enumerate}
\upshape
\item[(i)] If $K$ is nonempty, closed, and convex, and either
has nonempty interior or is weakly compact, then $N_K$ is
distinguished.
\item[(ii)] Every maximal monotone operator with an affine
graph is distinguished.
\item[(iii)] If $f$ is proper, lower semicontinuous and convex and
is continuous at some point where it is finite, then $\partial f$
is distinguished. On a barreled LCS the same holds if
$\operatorname{core}(\operatorname{dom}f)\ne\emptyset$.
Under either of these two hypotheses,
$D(\partial f)$ and $\operatorname{dom}f$ are nearly solid and
have the same interior and closure. On a Banach space,
$\partial f$ is distinguished without either additional condition.
Consequently, $D(\partial f)$ is thick.
\item[(iv)] On a Banach space, every maximal monotone operator
with closed convex domain is distinguished.
\end{enumerate}
\end{proposition}
\begin{proof}
For \textup{(i)}, suppose $K\cap\operatorname{int}C\ne\emptyset$.
The normal-cone sum formula gives $N_K+N_C=N_{K\cap C}$.
If $K$ has nonempty interior, so does $K\cap C$, by density of
$\operatorname{int}K$ in $K$. If $K$ is weakly compact, then so
is $K\cap C$, since $C$ is closed and convex, hence weakly
closed. The normal cone of a closed convex set with nonempty
interior is maximal monotone. The same is true for a nonempty
weakly compact convex set. Given $x$ outside it, strongly
separate $x$ by a continuous functional and choose a maximizer
of that functional on the set. The functional is a normal at
the maximizer. Its positive multiples rule out any point with
first coordinate $x$ in the monotone polar. At points of the set,
testing against all zero normals gives the normal-cone inequality.

For \textup{(ii)}, apply the exact restriction formulas proved
below. The graph identity at $x\in V$ gives identifiability,
because $N_{\overline V}(x)=\{0\}$. The domain of an affine
operator is convex, hence thick. The Hausdorff LCS characterization
in Theorem~\ref{univers-dist} gives distinguishedness.

For \textup{(iii)}, for an eligible $C$ the continuous-summand
subdifferential rule gives $\partial f+N_C=\partial(f+\iota_C)$.
If $f$ is continuous at a finite point, that point is interior
to its domain, and $f$ is continuous throughout the interior
of its domain. Taking a segment from that point toward a point
of $D(\partial f)\cap\operatorname{int}C$ shows that
$\operatorname{int}(\operatorname{dom}f)\cap\operatorname{int}C$
is nonempty. Thus $f+\iota_C$ is continuous at a finite point and
its subdifferential is maximal monotone
\cite[Theorem~9]{Voisei2016}. In the barreled case a proper
lower semicontinuous convex function with nonempty algebraic
interior of its domain has nonempty domain interior and is
continuous there \cite[Theorem~10]{Voisei2016}.
In both continuity cases every interior point of $\operatorname{dom}f$
has a continuous subgradient by the supporting-hyperplane theorem
for a convex function continuous at that point. Hence
$\operatorname{int}(\operatorname{dom}f)\subseteq D(\partial f)
\subseteq\operatorname{dom}f$. The interior of the convex domain
is dense in it, which gives the stated equalities and near solidity.
On a Banach space the maximal monotonicity
of $\partial(f+\iota_C)$ holds for every proper lower
semicontinuous convex $f+\iota_C$
\cite{Rockafellar1970Subdiff}. Each case gives
distinguishedness. The thickness conclusion follows from
Lemma~\ref{lem:normal-stability}.

For \textup{(iv)}, let $C\subset X$ be closed and convex and let
$a\in D(A)\cap\operatorname{int}C$. The normal cone $N_C$ is maximal
monotone and has domain $C$. Since $D(A)-C$ contains $a-C$,
it contains a neighborhood of zero, so
$\bigcup_{\lambda>0}\lambda(D(A)-C)=X$. The closed-convex-domain sum
theorem \cite[Theorem~1.1]{Voisei2006ClosedDomains} therefore gives
$A+N_C\in\mathfrak{M}(X)$. Thus $A$ is distinguished.
\end{proof}

\medskip
\noindent\textit{Path connectedness in thin tubes.}
Let $f$ be proper, lower semicontinuous and convex on a Banach
space $X$. Vesel\'y's path connectedness theorem
\cite{Vesely2009} for subdifferentiability domains also gives
almost convexity by localization. Indeed, let
$a,b\in D(\partial f)$ and $\varepsilon>0$, and set
$C=[a,b]+\tfrac{\varepsilon}{2}\overline B_X$, where
$\overline B_X$ is the closed unit ball. Since
$a,b\in\operatorname{int}C$, the continuous-summand rule gives
\[
D\bigl(\partial(f+\iota_C)\bigr)=D(\partial f)\cap C.
\]
Applying Vesel\'y's theorem to $f+\iota_C$ (with the affine case
immediate) joins $a$ and $b$ by a path in $D(\partial f)\cap C$,
hence in the open $\varepsilon$-tube about $[a,b]$. Thus
$D(\partial f)$ is almost convex and, by
Proposition~\ref{prop:almost-convex}, thick.

\Needspace{5\baselineskip}
\begin{theorem}[Exact restriction formulas for convex graphs]\label{thm:affine-restriction}
Let $A$ be monotone with a convex graph and let $V$ be open and
convex with $D(A)\cap V\ne\emptyset$. For every $(x,x^*)$,
\begin{equation}\label{eq:affine-restriction}
\begin{split}
\varphi_{A|_V}(x,x^*)&=\varphi_{A|_{\overline V}}(x,x^*)\\
 &=\inf_{p\in X^*}
       \{\varphi_A(x,p)+\sigma_{\overline V}(x^*-p)\}.
\end{split}
\end{equation}
The infimum is attained whenever finite. If $A$ is maximal
monotone, then
\[
 [\varphi_{A|_V}\le c]\cap(\overline V\times X^*)
       = \operatorname{Graph}(A+N_{\overline V}).
\]
\end{theorem}

\begin{proof}
Write $c_A=c+\iota_{\operatorname{Graph}A}$. For graph points
$z_1,z_2$ and $0\le t\le1$, the identity
\[
c(tz_1+(1-t)z_2)=t c(z_1)+(1-t)c(z_2)-t(1-t)c(z_1-z_2)
\]
and monotonicity prove convexity of $c_A$. For $U=V$ or
$U=\overline V$, $c_{A|_U}=c_A+\iota_{U\times X^*}$.
The indicator is continuous at a point of $\operatorname{Graph}A$
above $V$. Apply the exact conjugate sum formula
\cite[Theorem~2.8.7(iii)]{Zalinescu2002} in $\tau\times w^*$,
using the pairing
$(x,x^*)\cdot(u,u^*)=\langle x,u^*\rangle+\langle u,x^*\rangle$.
The conjugate of the indicator at $(y,q)$ is infinite if $y\ne0$
and equals $\sigma_U(q)$ if $y=0$. Since
$\sigma_V=\sigma_{\overline V}$, this gives
\eqref{eq:affine-restriction} and attainment.

Now let $x\in\overline V$ and $\varphi_{A|_V}(x,x^*)\le c(x,x^*)$,
and suppose $A$ is maximal monotone. The value is finite because
the restricted graph is nonempty. Choose an attaining $p$. Then
\[
\begin{aligned}
c(x,x^*)&\ge\varphi_{A|_V}(x,x^*)\\
 &=\varphi_A(x,p)+\sigma_{\overline V}(x^*-p)\\
 &\ge\langle x,p\rangle+\langle x,x^*-p\rangle=c(x,x^*).
\end{aligned}
\]
Both individual lower bounds must be equalities. Therefore
$p\in A(x)$ and $x^*-p\in N_{\overline V}(x)$. Conversely, if
$x^*=p+n$ with $p\in A(x)$ and $n\in N_{\overline V}(x)$, then
for every $(u,q)\in\operatorname{Graph}(A|_V)$,
\[
 \langle x-u,x^*-q\rangle
 =\langle x-u,p-q\rangle+\langle x-u,n\rangle\ge0 .
\]
This proves the reverse inclusion.
\end{proof}

\Needspace{9\baselineskip}
\subsection{Operators with nonempty domain interior}

\begin{proposition}\label{prop:nonempty-interior}
Let $X$ be a barreled LCS, and let $T\in\mathfrak M(X)$ have
nonempty domain interior. Then $T$ is distinguished if and only
if $\overline{D(T)}$ is convex. In that case every convex set
meeting $\operatorname{int}D(T)$ locates $T$.
\end{proposition}
\begin{proof}
Necessity follows from Lemma~\ref{lem:normal-stability}
and Lemma~\ref{thm:boundary-thickness}. For sufficiency, write
$K=\overline{D(T)}$ and assume that $K$ is convex.
By \cite[Theorem~2]{Voisei2016},
$\operatorname{int}D(T)=\operatorname{int}K$,
$K=\overline{\operatorname{int}K}$,
and $T$ is locally equicontinuous on $\operatorname{int}K$.
These relations are often described by saying that $D(T)$
is \emph{nearly solid}.

We first prove the assertion about location. Let $V$ be convex and
meet $\operatorname{int}K$. Let $(x,x^*)\in V\times X^*$ be
monotonically related to $T|_V$. Translate a point of $V\cap\operatorname{int}K$ and
one of its values to zero. Suppose $x\notin D(T)$.
There is $0<t\le1$ with $tx\in\operatorname{bd}K$ and
$sx\in V\cap\operatorname{int}K$ for $0\le s<t$.
For $0<s<t$ choose $q_s\in T(sx)$. Monotone relatedness gives
$(1-s)\langle x,x^*-q_s\rangle\ge0$, while monotonicity
with $(0,0)$ gives $\langle x,q_s\rangle\ge0$.
Equation \eqref{eq:monotone-bound}, applied to $T$, now gives
$s_W(q_s)\le s\langle x,q_s\rangle+P(sx)+1$, a uniform bound.
A weak-star subnet as $s\uparrow t$ gives $q\in T(tx)$ by
maximality and equicontinuity, as in the proof of
Theorem~\ref{thm:single-boundary-sum}. If $t=1$, this already
contradicts $x\notin D(T)$. If $t<1$, take $0\ne n\in N_K(tx)$.
Then $\langle x-tx,n\rangle>0$ since $0\in\operatorname{int}K$,
and $q+kn\in T(tx)$ for every $k\ge0$ by maximality. Testing
monotone relatedness against these values gives a contradiction.
Thus $V$ locates $T$. Since every open convex set meeting $D(T)$
meets $\operatorname{int}K$ by density, $T$ is locatable.

The equality of interiors and the density relation proved above
make $D(T)$ nearly solid. By Proposition~\ref{prop:almost-convex},
$D(T)$ is thick.
Maximality, locatability, and Theorem~\ref{univers-dist}
give distinguishedness.
\end{proof}

\Needspace{5\baselineskip}
\begin{corollary}[Consequences for sums]
Under the assumptions on $B$ and the interiority qualification in
Theorem~\ref{univers-dist}, the sum $A+B$ is distinguished if $A$
is maximal monotone with affine graph, is maximal monotone with
nearly solid domain, or is one of the convex subdifferentials
in Proposition~\ref{prop:examples}. In particular, on a Banach space
the subdifferential conclusion holds for every proper lower
semicontinuous convex function, and the nearly solid conclusion
applies to every maximal monotone $A$ with nonempty domain interior.
\end{corollary}
\begin{proof}
Use Proposition~\ref{prop:examples},
Proposition~\ref{prop:nonempty-interior}, and the stability
conclusion of Theorem~\ref{univers-dist}. For the Banach-space
statement, the domain-closure convexity of an operator with
nonempty domain interior follows from the classical result of
Rockafellar recalled in \cite[Fact~2.1]{BorweinYao2014}.
\end{proof}

\Needspace{5\baselineskip}
\begin{remark}[Reduction through the normal cone]
In the setting of Theorem~\ref{thm:single-boundary-sum}, assume
the full condition \eqref{eq:boundary-approximation} for
$C=\overline{D(B)}$. The reduction in
\cite[Theorems~31--33]{VoiseiUnpublished} then applies.
Corollary~\ref{cor:normal-and-full} gives identifiability of
$T=A+N_C$, and Corollary~\ref{cor:open-domain} applies to $T$ and
$B$ because $D(T)\subseteq C$. Since $B+N_C=B$, one has
$T+B=A+B$. This explains the role of the normal cone in that
reduction. Under the weaker hypothesis \eqref{eq:pair-test},
the intermediate sum $T$ can fail to be maximal monotone, as in
Remark~\ref{rem:barrier}.
\end{remark}

\section{Boundary geometry of normal-cone perturbations}
\label{sec:boundary-orbits}

For a nonempty closed convex set $C$, $x\in X$, and $a\in C$, put
\[
\begin{aligned}
t_C(x,a)&=\min\{t\in[0,1]:(1-t)x+ta\in C\},\\
b_C(x,a)&=(1-t_C(x,a))x+t_C(x,a)a .
\end{aligned}
\]
The minimum exists by closedness of $C$. If $x\in C$ it is zero and
$b_C(x,a)=x$. If $x\notin C$, the point $b_C(x,a)$ belongs to
$\operatorname{bd}C$. If additionally $a\in\operatorname{int}C$,
then the crossing is unique and $0<t_C(x,a)<1$.

\Needspace{5\baselineskip}
\begin{proposition}[Continuity of the crossing map]\label{prop:crossing-cont}
If $\operatorname{int}C\ne\emptyset$, both $t_C$ and $b_C$ are
continuous on $X\times\operatorname{int}C$.
\end{proposition}
\begin{proof}
Fix $(x,a)\in X\times\operatorname{int}C$ and write
$t=t_C(x,a)$. For $0\le r<t$, $(1-r)x+ra$ is outside the closed
set $C$, and remains outside under small changes of $(x,a)$.
Hence $t_C$ at the nearby pairs is greater than $r$.
For $t<r<1$, $(1-r)x+ra$ is in $\operatorname{int}C$, because
it lies on the segment from the first hitting point to $a$.
It remains in $\operatorname{int}C$ under small changes of $(x,a)$,
so nearby hitting parameters are at most $r$.
Since $t<1$ and $t_C\ge0$, these estimates prove continuity,
including at $t=0$. The assertion for $b_C$ follows.
\end{proof}

\Needspace{5\baselineskip}
\begin{proposition}[Crossings of the domain closure]\label{prop:trace-closure}
For $a\in S\cap\operatorname{int}C$,
\[
\operatorname{Tr}_{\operatorname{bd}C}(a;S)
\subseteq\operatorname{Tr}_{\operatorname{bd}C}(a;\overline S)
\subseteq\overline{\operatorname{Tr}_{\operatorname{bd}C}(a;S)}.
\]
Likewise
$\operatorname{Tr}_{\operatorname{bd}C}S\subseteq
 \operatorname{Tr}_{\operatorname{bd}C}\overline S\subseteq
 \overline{\operatorname{Tr}_{\operatorname{bd}C}S}$.
Consequently $S$ is thick on $\operatorname{bd}C$ if and only if
$\operatorname{Tr}_{\operatorname{bd}C}\overline S
\subseteq\overline{S\cap\operatorname{bd}C}$.
\end{proposition}
\begin{proof}
The first inclusions follow from $S\subseteq\overline S$.
For the other inclusions use Proposition~\ref{prop:crossing-cont}.
An exterior endpoint in $\overline S$ can be approximated by
points of $S\setminus C$, because $X\setminus C$ is open.
An interior endpoint in $\overline S$ can likewise be approximated
by points of $S\cap\operatorname{int}C$. Approximate both endpoints
using the product of the two directed sets when necessary.
\end{proof}

For $x\in X$ define
\[
O_C(x)=\operatorname{bd}C\cap
 \bigl(\operatorname{conv}(\{x\}\cup\operatorname{int}C)
       \setminus\{x\}\bigr).
\]
It is the set of boundary points reached on segments from $x$ to
interior points of $C$, with $x$ itself excluded. When
$\operatorname{int}C\ne\emptyset$, it is nonempty exactly when $x$
is outside $C$. Also set
\[
P_C(x)=\{a\in\operatorname{bd}C:\ \exists\,0\ne n\in N_C(a)
                         \text{ with }\langle x-a,n\rangle\le0\}.
\]

\Needspace{5\baselineskip}
\begin{proposition}[Boundary orbits and the monotone polar]\label{prop:boundary-orbits}
Let $C$ be closed and convex with nonempty interior.
For $x\notin C$, $O_C(x)$ is relatively open in $\operatorname{bd}C$
and is disjoint from $\overline{P_C(x)}$. For an arbitrary operator $T$, put
\[
 H=\bigcap_{\substack{a\in D(T)\cap C\\ n\in N_C(a)}}
     \{z\in X\mid \langle z-a,n\rangle\le0\},
\]
where the empty intersection is $X$. Then
\begin{equation}\label{eq:normal-phi}
 \varphi_{T+N_C}(x,x^*)=
 \begin{cases}
 \varphi_{T|_C}(x,x^*),& x\in H,\\
 +\infty,& x\notin H .
 \end{cases}
\end{equation}
Thus $(x,x^*)$ is monotonically related to $T+N_C$ if and only if
it is monotonically related to $T|_C$ and $x\in H$.
In particular, for $x\notin C$,
\[
\varphi_{T+N_C}(x,x^*)<+\infty
\quad\Longrightarrow\quad
O_C(x)\cap\overline{D(T)\cap\operatorname{bd}C}=\emptyset .
\]
\end{proposition}
\begin{proof}
For $x\notin C$, the union of
$(1-t)x+t\operatorname{int}C$, $0<t\le1$, is open. Its intersection
with $\operatorname{bd}C$ is $O_C(x)$. If $a\in O_C(x)$, there is
$y\in\operatorname{int}C$ with $a=(1-t)x+ty$ for some $0<t<1$.
Every $0\ne n\in N_C(a)$ satisfies $\langle a-y,n\rangle>0$,
because a neighborhood of $y$ is in $C$. Since
$x-a=t(a-y)/(1-t)$, it follows that $\langle x-a,n\rangle>0$.
Thus $O_C(x)\cap P_C(x)=\emptyset$. Since $O_C(x)$ is relatively
open and $\operatorname{bd}C$ is closed,
$O_C(x)\cap\overline{P_C(x)}=\emptyset$.

For fixed $a\in D(T)\cap C$ and $a^*\in T(a)$, adding
$n\in N_C(a)$ to $a^*$ increases the affine expression in the
Fitzpatrick supremum by $\langle x-a,n\rangle$. Its supremum over
the cone is attained at $n=0$ if $x\in H$. If $x\notin H$ some
such pairing is positive, and positive multiples of the same
normal give an infinite supremum. This proves
\eqref{eq:normal-phi} and the polar equivalence. Now assume
$x\notin C$ and $\varphi_{T+N_C}(x,x^*)<+\infty$, so $x\in H$.
Each boundary point has a nonzero normal by separation, so
$D(T)\cap\operatorname{bd}C\subseteq P_C(x)$. The disjointness
proved above gives the last assertion.
\end{proof}

\Needspace{5\baselineskip}
\begin{lemma}[Boundary contact under maximality]\label{lem:boundary-contact}
If $T$ is monotone and $T+N_C$ is maximal monotone, where $C$ is
closed and convex, then either $D(T)\cap\operatorname{bd}C\ne\emptyset$
or $D(T)\subseteq\operatorname{int}C$.
\end{lemma}
\begin{proof}
In the absence of boundary contacts, $T+N_C=T|_{\operatorname{int}C}$,
which is a restriction of $T$. Maximality makes the graphs equal.
\end{proof}

\section{Further equicontinuity and boundary estimates}
\label{sec:estimates}

The estimate in Lemma~\ref{lem:polar-estimates} also provides
bounds along entire segments and a normalization of dual values
near the domain boundary. We give these consequences separately,
following \cite[Proposition~27 through Proposition~30]{VoiseiUnpublished}.

\Needspace{5\baselineskip}
\begin{proposition}[A directional lower bound on a tube]\label{prop:directional-bound}
Suppose $B$ is monotone, its domain is nearly solid, and $B$ is
locally equicontinuous on $\operatorname{int}D(B)$.
If $a\in\operatorname{int}D(B)$ and
$x\notin\operatorname{bd}D(B)$, some open convex
zero-neighborhood $U$ satisfies
\[
\inf\{\langle x-u,q\rangle:\
  u\in D(B)\cap([a,x]+U),\ q\in B(u)\}>-\infty.
\]
In particular, the local equicontinuity hypothesis is automatic
in a barreled LCS.
\end{proposition}
\begin{proof}
Translate $a$ to zero and let $C=\overline{D(B)}$.
If $x\in\operatorname{int}C$, cover $[0,x]$ by finitely many
equicontinuity neighborhoods in $\operatorname{int}C$.
As in Proposition~\ref{prop:compact-tubes}, shrink a tube around
the segment so that the associated continuous seminorm of the
union stays bounded on the tube. Then
$|\langle x-u,q\rangle|$ is uniformly bounded there.

If $x\notin C$, let $b=tx$ be the crossing, with $0<t<1$.
Lemma~\ref{lem:polar-estimates} gives a uniform lower bound in a
neighborhood $O$ of $b$. Choose $0<s<t$ with
$[sx,b]\subset O$ and an open equicontinuity tube around $[0,sx]$
inside $\operatorname{int}C$, whose continuous seminorm is bounded
there. The union of this tube with $O$ is open and contains
$[0,x]\cap C=[0,b]$. A sufficiently thin tube around $[0,x]$
meets $C$ only in that union. Otherwise a net of points of $C$
in thinner tubes and outside the union would have a subnet
converging to a point of $[0,x]\cap C$ outside the union,
by compactness of the segment. The lower bounds on the two
neighborhoods now give the claim.
\end{proof}

\Needspace{5\baselineskip}
\begin{remark}
The exclusion of boundary targets cannot be dropped. For $B=N_C$
on $\mathbb R^2$ with $C$ the closed unit disk, take $x\in\operatorname{bd}C$
and any distinct $u\in\operatorname{bd}C$ arbitrarily near $x$.
Then $\langle x-u,u\rangle=-\tfrac12\|x-u\|^2<0$, and
$k u\in N_C(u)$ for every $k\ge0$. Thus unboundedly negative
pairings occur in every neighborhood of $x$.
\end{remark}

\Needspace{5\baselineskip}
\begin{lemma}[Weak-star limits of vanishing rescalings]\label{lem:rescaled-normals}
Let $T$ be monotone and $(x_i,p_i)\in\operatorname{Graph}T$,
with $x_i\to x$ and $\lambda_i\ge0$ tending to zero.
If $(\lambda_i p_i)$ is equicontinuous, it has a weak-star
convergent subnet, and every such limit $n$ satisfies
\[
\langle u-x,n\rangle\le0\qquad (u\in D(T)).
\]
Equivalently $n\in N_{\overline{\operatorname{conv}D(T)}}(x)$.
\end{lemma}
\begin{proof}
The rescaled values lie in a weak-star compact polar.
Multiply monotonicity against $(u,u^*)\in\operatorname{Graph}T$
by $\lambda_i$. Along a weak-star convergent subnet,
equicontinuity gives $\langle x_i-x,\lambda_i p_i\rangle\to0$,
and $\lambda_i\langle x_i-u,u^*\rangle\to0$.
This yields the asserted inequality, which extends to the closed
convex hull. The primal limit $x$ belongs to that hull.
\end{proof}

\Needspace{5\baselineskip}
\begin{proposition}[Normalized normals at a domain limit]\label{prop:normalized-normals}
Let $B$ be monotone and locally equicontinuous at
$a\in\operatorname{int}D(B)$. Choose a symmetric open convex
zero-neighborhood $W$ such that $a+W\subset D(B)$ and
$B(a+W)\subset W^\circ$. Put
$P_a(v)=\sup_{q\in B(a+W)}|\langle v,q\rangle|$.
For every $(u,q)\in\operatorname{Graph}B$,
\[
s_W(q)\le \langle u-a,q\rangle+P_a(u-a)+1<+\infty .
\]
If $(u_i,q_i)\in\operatorname{Graph}B$, $u_i\to x$, and
$s_W(q_i)\to+\infty$, then a subnet of
$q_i/s_W(q_i)$ converges weak-star to a normal
$n\in N_{\overline{\operatorname{conv}D(B)}}(x)$, and every
such limit satisfies $\langle x-a,n\rangle\ge1$.
\end{proposition}
\begin{proof}
The inequality is \eqref{eq:monotone-bound} after translating $a$.
Eventually $0<s_W(q_i)<+\infty$, and symmetry gives
$q_i/s_W(q_i)\in W^\circ$. Apply
Lemma~\ref{lem:rescaled-normals} with $\lambda_i=1/s_W(q_i)$.
Divide the displayed estimate by $s_W(q_i)$. The quantities
$P_a(u_i-a)$ are eventually bounded by continuity.
Along a weak-star convergent subnet,
$\langle u_i-a,q_i/s_W(q_i)\rangle\to\langle x-a,n\rangle$
by equicontinuity. The limit of the left side is one.
\end{proof}

\Needspace{11\baselineskip}
\section{Comparison with the literature and the failure of the sum conjecture}
\label{sec:sum-literature}

\subsection{Positive results}

\paragraph{Universal stability.}
In Banach spaces the $C_0$-maximality of Verona and Verona
\cite[Definition~2.1, Theorem~4.1, and Remark~1.2]{VeronaVerona2022}
is precisely distinguishedness for a nonempty operator. Their
theorem gives maximal monotonicity of $A+B$ if $A$ and $B$ are
maximal monotone, \eqref{eq:qualification} holds and
$A+N_{\overline{D(B)}}$ is $C_0$-maximal. In particular, a
$C_0$-maximal first summand yields a $C_0$-maximal sum. Testing
with $B=N_C$ gives the converse for the universal assertion.
Thus the equivalence of \textup{(ii)} and \textup{(iii)} of
Theorem~\ref{univers-dist} and the stability of the resulting sums
are known in Banach spaces. The intrinsic condition \textup{(i)}
isolates the domain geometry needed in addition to identifiability.

\paragraph{A fixed pair.}
Let $A,B\in\mathfrak M(X)$ on a Banach space, assume
\eqref{eq:qualification}, and set $C=\overline{D(B)}$.
Yao \cite[Theorem~3.2]{Yao2015} proves maximal monotonicity of
$A+B$ if $A+N_C$ is of type \textup{(FPV)}.
If $A$ itself is of type \textup{(FPV)}, Corollary~\ref{cor:normal-and-full}
gives the exact equivalence
\[
 A+N_C\text{ is of type \textup{(FPV)}}
 \quad\Longleftrightarrow\quad
 \operatorname{bd}C\cap\overline{D(A)\setminus C}
 \subseteq\overline{D(A)\cap\operatorname{bd}C}.
\]
In this case the boundary test verifies Yao's hypothesis using
only $D(A)$ and $C$. Theorem~\ref{thm:single-boundary-sum} gives
identifiability of the sum under \eqref{eq:pair-test}, which can
hold even if $A+N_C$ fails to be maximal monotone
(Remark~\ref{rem:barrier}). For full-domain $B$, maximal
monotonicity of the sum with an \textup{(FPV)} first summand was
proved by Yao \cite{Yao2011}.

\paragraph{Star centers.}
Borwein and Yao \cite[Theorem~3.3]{BorweinYao2014} assume that $A$
is of type \textup{(FPV)} and that there exists a star center of
$D(A)$ in $\operatorname{int}D(B)$. Such a point $a$ satisfies
$[a,u]\subset D(A)$ for every $u\in D(A)$. For
$C=\overline{D(B)}$, if $u_i\in D(A)\setminus C$ tends to a point
of $\operatorname{bd}C$, the crossings of $[a,u_i]$ are then
actual points of $D(A)\cap\operatorname{bd}C$ and converge to
that boundary point. Thus their star-center hypothesis implies
\eqref{eq:boundary-approximation}. Our proof uses only the
boundary approximation, without requiring membership of the whole
segment in $D(A)$. The earlier result of the author for \textup{(FPV)}
operators with convex domain and normal-cone partners
\cite{Voisei2010FPV} fits this comparison. In Banach spaces the
convexity of $\overline{D(A)}$ for an \textup{(FPV)} operator is
already known, as is convexity of $\overline{D(B)}$ for a maximal
monotone $B$ with nonempty domain interior
\cite[Theorem~2.6]{VeronaVerona2022}
\cite[Fact~2.1]{BorweinYao2014}. In fact,
\cite[Theorem~9]{Voisei2019} already yields convexity of
$\overline{D(A)}$ from local NI and monotonicity in a Hausdorff LCS.
For a fixed $B$ the extra condition in
Theorem~\ref{thm:single-boundary-sum} concerns only approximation
at boundary points in $D(B)$.

\paragraph{Intrinsic-core qualifications.}
A different extension weakens the interiority qualification in
Banach spaces.
Voisei and Z\u{a}linescu \cite[Theorem~4]{VoiseiZalinescu2010WC}
prove a composition rule for $L^*NL$ under intrinsic-core
conditions, where $L:X\to Y$ is continuous linear and $N$ is
maximal monotone. Their Corollary~4 applies this rule to the
diagonal map and proves maximal monotonicity of $A+B$ for two
maximal monotone operators such that
\[
 \operatorname{ic}D(A)\ne\emptyset,\qquad
 \operatorname{ic}D(B)\ne\emptyset,\qquad
 0\in\operatorname{ic}\bigl(D(A)-D(B)\bigr).
\]
Here $\operatorname{ic}E$ is the algebraic interior of $E$ relative
to its affine hull if the affine hull is closed, and is empty
otherwise. No type~\textup{(FPV)} or thickness hypothesis is
imposed on either summand. The use of intrinsic cores allows both
domains to have empty interior in the ambient space. For example,
if $E$ and $F$ are complementary nonzero closed subspaces of a
Hilbert space $X$, the result applies to $N_E+N_F$ because
$\operatorname{ic}E=E$, $\operatorname{ic}F=F$ and $E-F=X$,
although neither domain has nonempty interior.

Conversely, the first summand in
Theorem~\ref{thm:single-boundary-sum} need not have a nonempty
intrinsic core. For instance, on $X=\ell^2$ let
$f(x)=\tfrac12\sum_{n\ge1}n x_n^2$, with value $+\infty$ if the
series diverges. The function is proper, lower semicontinuous and
convex, being the supremum of its finite partial sums. Coordinate
variations at a subgradient point force the subgradient to have
coordinates $(nx_n)_{n\ge1}$. Conversely, if $(nx_n)_{n\ge1}\in\ell^2$,
the subgradient inequality follows by passing to the limit in
the corresponding inequalities for the finite partial sums.
Thus $D(\partial f)=\{x\in\ell^2:(nx_n)_{n\ge1}\in\ell^2\}$, a
linear subspace containing all finitely supported sequences but
excluding $(1/n)_{n\ge1}$. It is proper and dense, so its affine
hull is not closed and its intrinsic core is empty.
Theorem~\ref{thm:single-boundary-sum} applies to $A=\partial f$
and any full-domain maximal monotone $B$, since convex
subdifferentials on Banach spaces are distinguished and the
boundary test at $C=X$ is vacuous. Corollary~4 of
\cite{VoiseiZalinescu2010WC} does not apply to this pair. Thus
neither criterion subsumes the other. In a different direction,
\cite[Corollary~3.5]{VoiseiZalinescu2009SR} assumes strong
representability of both summands and
$0\in\operatorname{ic}(D(A)-D(B))$, without requiring either
intrinsic core separately to be nonempty, and concludes strong
representability of the sum. This also gives another class of
distinguished operators on Banach spaces. If $A$ is strongly
representable and $C$ is eligible, then $N_C=\partial\iota_C$ is
strongly representable \cite[Remark~3.6]{VoiseiZalinescu2009SR} and $0\in\operatorname{int}(D(A)-C)$.
The cited corollary gives strong representability, hence maximal
monotonicity, of $A+N_C$. Thus every strongly representable
operator has a thick domain by Lemma~\ref{lem:normal-stability}.

\subsection{The 2026 counterexamples}

Yang \cite{Yang2026} constructs maximal monotone operators with
nonmaximal sums under Rockafellar's interiority condition. The
counterexamples include full-domain positive rank-one perturbations
\cite[Proposition~4]{Yang2026} and normal-cone perturbations,
including normal cones to closed balls \cite[Proposition~B.5]{Yang2026}.
For a full-domain partner $B$, the set $\overline{D(B)}$ is $X$,
so \eqref{eq:boundary-approximation} is vacuous. Consider the unweighted operator $A$ of
\cite[Definition~8]{Yang2026}. It is representable by maximal
monotonicity, but fails local NI and has nonconvex domain closure.
For the local failure, use the witness $(0,-Sg)$ of
\cite[Corollary~A.3]{Yang2026}, where
$S=\|\omega_0\|_2^2=\pi^2/96$ for this curve. On the open half-space
$V=\{x\mid\langle x,g\rangle>-1\}$, all the domain points have
$\langle x,g\rangle>1$. Replacing the dual coordinate $-Sg$ by
$-(S+\delta)g$, where $\delta>0$, increases the monotonicity gap
against each $(x,a)\in\operatorname{Graph}(A|_V)$ by
$\delta\langle x,g\rangle>\delta$. In fact the new gap at
height $t>1$ is
\[
 t^2-1-\|\omega_{t-1}\|_2^2+(S+\delta)t .
\]
Every $t>1$ occurs, and the expression tends to $\delta$ as
$t\downarrow1$. Thus
\[
 \varphi_{A|_V}(0,-(S+\delta)g)=-\delta
 <\langle 0,-(S+\delta)g\rangle ,
\]
which violates \eqref{eq:locally-ni}. Yang's
description of the domain closure \cite[Corollary~1]{Yang2026}
also supplies the geometric failure for the half-space
$C=\{x\mid\langle x,g\rangle\ge-1\}$: the domain misses its
boundary, but points from the negative branch approach
that boundary.

Bo\c{t} \cite{Bot2026} gives a simplified counterexample on
$c_0(\mathbb N_0\times\mathbb N)$ based on Yang's construction.
It allows the two conditions to be tested explicitly for the same
normal-cone partner. Use the operator $A$ and the half-space
$C=\{x\mid x_{0,1}\ge-1\}$ from \cite[Corollary~5]{Bot2026}.
Every point of $D(A)$ satisfies $|x_{0,1}|>1$, so
$D(A)\cap\operatorname{bd}C=\emptyset$. Denote the coordinate
vectors by $e_{b,j}$ and the corresponding dual coordinate
functionals by $e_{b,j}^*$. Taking the points of
\cite[Lemma~3]{Bot2026} with first coordinate $-t$, $t>1$, gives
\[
x(t)=-t e_{0,1}-\sum_{b\ge1}(4t)^{-b}e_{b,1}
\in D(A)\setminus C.
\]
As $t\downarrow1$, these points converge in norm to the point given
by the same formula at $t=1$. This follows from convergence of
each coefficient and the uniform geometric bound on the tails.
The limit belongs to $\operatorname{bd}C$. Hence
\[
\operatorname{bd}C\cap\overline{D(A)\setminus C}\ne\emptyset,
\qquad \overline{D(A)\cap\operatorname{bd}C}=\emptyset,
\]
so \eqref{eq:boundary-approximation} fails. The two branches
also show that $\overline{D(A)}$ is not convex, because a midpoint
of points with first coordinates $2$ and $-2$ has first coordinate
zero. To test the local condition, put $V=\operatorname{int}C$.
On $D(A)\cap V$ the normal cone vanishes and the domain restriction
is the positive branch. For $x$ on that branch and $s=x_{0,1}>1$,
the coordinate formula in \cite[Corollary~5]{Bot2026} gives
\[
 \langle -x,-e_{0,1}^*-Ax\rangle
 =s+\langle x,Ax\rangle
 =s^2-\frac{1}{4s^2-1}>\frac23 .
\]
There are domain points with $s\downarrow1$ by
\cite[Lemma~3]{Bot2026}, so the infimum is $2/3$. Hence
\[
 \varphi_{A|_V}(0,-e_{0,1}^*)=-\tfrac23
 <\langle 0,-e_{0,1}^*\rangle .
\]
Thus both the local inequality and the boundary approximation
condition fail for this example.

\subsection{Negative answers to the restricted sum questions for type
\texorpdfstring{\textup{(FPV)}}{(FPV)}}

On a Banach space, for a nonempty maximal monotone operator $A$,
type \textup{(FPV)} is equivalent to identifiability, and hence to
representability together with local NI
\cite[Definitions~3--5 and Theorem~23]{Voisei2019}.
Consequently, for any fixed maximal monotone $A$ of type
\textup{(FPV)}, Theorem~\ref{univers-dist} gives the equivalence
\[
\begin{aligned}
&D(A)\text{ is thick}\\
&\quad\Longleftrightarrow\quad
 A+N_C\in\mathfrak M(X)
 \quad\text{for every eligible closed convex }C\\
&\quad\Longleftrightarrow\quad
 A+B\in\mathfrak M(X)
 \quad\text{for every eligible maximal monotone }B .
\end{aligned}
\]
Here eligibility means the corresponding interiority condition.
In a Banach space it already ensures convexity of
$\overline{D(B)}$. By Lemma~\ref{thm:boundary-thickness},
the first condition amounts to
\eqref{eq:boundary-approximation} for every eligible $C$, because
$\overline{D(A)}$ is convex. The two problems in
\cite[Open Problems~4.8 and~4.9]{BorweinYao2014} therefore ask,
respectively, whether the second and third conditions above hold
for every $A$ of type \textup{(FPV)}. The normal-cone question
goes back to Simons \cite[Problem~41.2]{Simons1998}.

Example~\ref{ex:boundary-condition-halfspace} answers both
questions in the negative. Its first summand is of type
\textup{(FPV)}, but $D(A)$ misses the separating hyperplane
$\ker g$ and meets both open half-spaces. For the closed
half-space $C=\{x\mid\langle x,g\rangle\le0\}$, $A+N_C$ is a
proper restriction of $A$. This resolves Problem~4.8. The choice
$B=N_C$ meets \eqref{eq:qualification} and resolves Problem~4.9.

Problem~4.7 of \cite{BorweinYao2014} asks whether a maximal
monotone operator with convex domain must be of type \textup{(FPV)}.
Example~\ref{ex:thick-without-lni} shows that almost convexity of
the domain does not suffice. The midpoint calculation in that
example explains why it does not settle the convex-domain question.

\Needspace{8\baselineskip}
\pdfbookmark[1]{References}{references}

\end{document}